\documentclass{amsart}
\usepackage{amsthm,amssymb,latexsym,amsxtra}
\usepackage{hyperref}

\usepackage[cmtip,all]{xy}

\newcommand{\lto}{\longrightarrow}
\newcommand{\eto}{\hookrightarrow} 
\newcommand{\tto}{\twoheadrightarrow}

\DeclareMathOperator{\Spec}{Spec}

\DeclareMathOperator{\Aut}{Aut}

\DeclareMathOperator{\Imm}{Im}
\DeclareMathOperator{\Hom}{Hom}
\DeclareMathOperator{\Var}{Var}
\DeclareMathOperator{\Sets}{Sets}

\DeclareMathOperator{\Pic}{Pic}

\theoremstyle{plain}
\newtheorem{theorem}{Theorem}[section]

\newtheorem{lemma}[theorem]{Lemma}
\newtheorem{proposition}[theorem]{Proposition}

\theoremstyle{definition}
\newtheorem{definition}[theorem]{Definition}
\newtheorem{example}[theorem]{Example}
\newtheorem{remark}[theorem]{Remark}
\newtheorem{block}[theorem]{}

\theoremstyle{remark}
\newtheorem*{notation}{Notation and conventions}

\title[Hurwitz moduli varieties]{Hurwitz moduli varieties parameterizing 
covers of an algebraic curve with a fixed monodromy group}
\author[V.~Kanev]{Vassil Kanev}
\date{}
\address{V. Kanev, Institute of Mathematics and Informatics, 
         Bulgarian Academy of Sciences, 8 Acad. Georgi Bonchev Str.
         1113 Sofia (BULGARIA).}
 \email{kanev@math.bas.bg}

\begin{document}

\begin{abstract}
Given a smooth, projective curve $Y$, an integer $n \in \mathbb{N}$ and a transitive subgroup of the symmetric group $G\subset S_d$, we study smooth, proper \linebreak
families, parameterized by algebraic varieties, of $d$-sheeted covers of $Y$, branched in $n$ points, whose monodromy group equals $G$. If the centralizer of $G$ in $S_d$ is trivial we prove that the Hurwitz space, parameterizing equivalence classes of covers of this type, is a fine moduli variety and construct explicitly the universal family. If the centralizer is not trivial we prove that the Hurwitz space is a coarse moduli variety. We study the case when $G = W$ is a Weyl group of an irreducible root system $R$, acting on a $W$-orbit of a fundamental weight of $R$ and more generally when $W$ is a finite, irreducible Coxeter group acting on a $W$-orbit of maximal parabolic subgroups. We determine in these cases when the Hurwitz space is  a fine moduli variety. We use classical tools  of  algebraic  topology  and  of  complex 
algebraic geometry.
\end{abstract}

\maketitle  

\section{Introduction}\label{s1}
Fulton studied in \cite{Fu} families of simple covers of $\mathbb{P}^1_{
\mathbb{Z}}$ of degree $d\geq 3$ branched in $n\geq 2d-2$ points, 
parameterized by schemes over $\mathbb{Z}$. He constructed a universal family 
and proved that over $\mathbb{C}$ its parameter scheme, endowed with the 
canonical complex space structure, is biholomorphic to the classical Hurwitz 
space $H^{d,n}$. 
\par
This paper is concerned with generalizing Fulton's 
results to degree $d$ covers of an arbitrary smooth, irreducible, projective 
curve $Y$, branched  in  $n$  points,  whose  monodromy  group  is  a  fixed 
transitive subgroup $G$ of $S_{d}$. We work over the field $\mathbb{C}$ and 
consider families parameterized by algebraic varieties, where classical tools 
from algebraic topology and complex analytic geometry may be applied. Given a 
finite set $\Lambda$, $|\Lambda| = d$, and a group $G$ which acts faithfully 
and transitively on 
$\Lambda$ on the right, we say that a $d$-sheeted cover $f:X\to Y$ is a 
$(\Lambda,G)$-cover if its monodromy group may be identified with $G$ acting on 
$\Lambda$. The Hurwitz space $H^{\Lambda,G}_{n}(Y)$ is an algebraic variety 
whose points correspond bijectively to the equivalence classes of $(\Lambda,G)
$-covers of $Y$ branched in $n$ points. If the centralizer of $G$ in the 
symmetric group $S(\Lambda)$ is trivial we construct explicitly 
a family of $(\Lambda,G)$-covers of $Y$, \linebreak
 $\mathcal{X}\to Y\times H^{\Lambda,G}_{n}(Y)$ and prove that it is universal 
for the smooth, proper families of $(\Lambda,G)$-covers of $Y$
branched in $n$ points, parameterized by algebraic 
varieties, i.e. 
$H^{\Lambda,G}_{n}(Y)$ is a fine moduli variety (Theorem~\ref{4.22} and 
Theorem~\ref{4.28}). If the condition 
$Z_{S(\Lambda)}(G)=\{1\}$ does not hold we prove that $H^{\Lambda,G}_{n}(Y)$ 
is a coarse moduli variety in the sense of \cite[Definition~5.6]{M2}. 
\par
$(\Lambda,W)$-covers of a curve $Y$, where $W$ is a Weyl group of an 
irreducible root system $R$ and $\Lambda$ is a $W$-orbit of weights of $R$ 
appear as spectral covers related to the theory of Lax pairs, algebraically 
integrable systems \cite{K9, Do, K5, Ks}. We study $H^{\Lambda,W}_{n}(Y)$ if 
$\Lambda = W\lambda$, where $\lambda$ is a fundamental weight of $R$ and more generally if 
$\Lambda$ is a $W$-orbit of maximal parabolic subgroups of a finite, irreducible 
Coxeter group W. In Theorem~\ref{5.19} we determine the pairs $(\Lambda,W)$, for which
$H^{\Lambda,W}_{n}(Y)$ is a fine moduli variety. Similarly we determine for a finite,
irreducible Coxeter group $W$ when the Hurwitz space $H^W_{n}(Y)$, which parameterizes 
Galois covers of $Y$ with Galois group isomorphic to $W$, is  a fine moduli variety 
(Theorem~\ref{5.7a}). The Hurwitz spaces of Galois covers of $\mathbb{P}^1$ with Galois group 
isomorphic to
a Weyl group were studied in \cite{K6}, those with Galois group isomorphic to a dihedral group in \cite{CLP}.
\par
When $(\Lambda,G) = (\Lambda,W)$, where $W$ is a Weyl group of an irreducible root system $R$ and 
$\Lambda$ is a $W$-orbit of weights of $R$, but also in many other cases, one may associate with a 
$(\Lambda,G)$-cover $f:X\to Y$ an abelian subvariety of the Jacobian of $X$, called Prym-Tyurin variety
\cite{K5,Do,CLRR}. 
Given  a  smooth, proper family of such covers one obtains a morphism of its parameter variety 
to a certain moduli space of  polarized  abelian  varieties. 
This approach to the 
moduli of polarized abelian varieties was used in \cite{K3, K4} where the 
unirationality of $\mathcal{A}_{3}(1,1,d)$ and $\mathcal{A}_{3}(1,d,d)$ with 
$2\leq d\leq 4$ was proved by means of families of simply ramified covers of 
elliptic curves branched in 6 points. The Prym--Tyurin morphism from a 
Hurwitz moduli space to $\mathcal{A}_{6}$ was used in \cite{Al} to prove that every 
sufficiently general principally polarized abelian variety of dimension 6 is 
isomorphic to a Prym--Tyurin variety of a cover of $\mathbb{P}^{1}$ of degree 
27, branched in 24 points, with monodromy group the Weyl group 
$W(E_{6})\subset S_{27}$. One expects that the Hurwitz moduli varieties may be used for a 
better understanding of the moduli spaces of polarized Abelian varieties of low dimension.
\par
The Hurwitz spaces parameterizing $d$-sheeted covers of $\mathbb{P}^1$ with a fixed monodromy 
group $G\subset S_d$ were first studied by Fried in \cite{Fr} in connection with the 
Inverse Galois Problem. The problem of constructing the Hurwitz moduli space was studied in 
\cite{We} and \cite{ACV} in a more general setup, over arbitrary algebraically closed fields and families 
prameterized by schemes. The existence of universal families, or coarse moduli schemes was proved
by complicated constructions in the framework of the theory of stacks. Our approach is simpler, the constructions via fundamental groups are explicit. We do not require any conditions on the ramification of the families $f:X\to Y\times S$, in fact we determine in Section~\ref{s4} the local analytic form of 
$f:X\to Y\times S$ at the ramification points of every proper, smooth family of covers of $Y$.
\par 
The monograph \cite{B-R} is devoted to  the 
Hurwitz schemes (or stacks) and of their  natural  compactifications. The authors
work with equivalence of covers different from the  one  considered in the present paper 
Namely two covers $\pi:C\to D$ and  $\pi':C'\to  D'$  are  considered 
equivalent if there is an isomorphism  $f:C\to  C'$  and  an 
isomorphism $h:D\to D'$ such that $\pi'\circ f=h\circ \pi$.  In  comparison, 
in our setup $D=D'=Y$ is a fixed curve and $h=id_{Y}$. 
\par
Section~\ref{s2} contains generalities on $(\Lambda,G)$-covers of $Y$ branched in $n$ points. We give the construction of the Hurwitz space $H_n^{\Lambda,G}(Y)$, an algebraic variety, whose points are in one-to-one correspondence with the equivalence classes of covers of $Y$ of this type. We discuss the relation with the Galois covers of $Y$ with Galois group isomorphic to $G$ (the $G$-covers) branched in $n$ points and with their Hurwitz space $H^G_n(Y)$.
\par
In Section~\ref{s3}, provided the centralizer $Z_{S(\Lambda)}(G)$ of $G$ in the symmetric group $S(\Lambda)$ is trivial, we construct in Theorem~\ref{4.22} a smooth, proper family of $(\Lambda,G)$-covers of $Y$ branched in 
$n$ points, $\phi:\mathcal{X}\to Y\times H_n^{\Lambda,G}(Y)$, such that every cover of $Y$ of this type is equivalent to a unique fiber of the family by a unique isomorphism over $Y$. The construction uses the universal family of $G$-covers of $Y$ branched in $n$ points \cite{K7}.
\par
In Section~\ref{s4} we study the moduli functor 
$\mathcal{H}^{\Lambda,G}_{Y,n}:\Var_{\mathbb{C}}\to (Sets)$ which associates with every algebraic variety 
$S$ the set of equivalence classes $[f:X\to Y\times S]$ of smooth, proper families of $(\Lambda,G)$-covers of $Y$ branched in $n$ points. If the centralizer $Z_{S(\Lambda)}(G)$ is trivial we prove in Theorem~\ref{4.28} that 
$H_n^{\Lambda,G}(Y)$ is a fine moduli variety for $\mathcal{H}^{\Lambda,G}_{Y,n}$ and the universal family is 
$\phi:\mathcal{X}\to Y\times H_n^{\Lambda,G}(Y)$, constructed in Section~\ref{s3}. If 
$Z_{S(\Lambda)}(G) \neq \{id_{\Lambda}\}$ we prove in Theorem~\ref{4.32a} that $H_n^{\Lambda,G}(Y)$ is a coarse moduli variety for the moduli functor $\mathcal{H}^{\Lambda,G}$. In Theorem~\ref{4.64} and Theorem~\ref{4.65} 
we give variants of Theorem~\ref{4.28} in which the $(\Lambda,G)$-covers have local monodromies at the branch points in a set of marked conjugacy classes of $G$. The particular case of $d$-sheeted covers of $Y$ with full monodromy group $S_d$, $d\geq 3$, is treated in Theorem~\ref{4.66}. Every $(\Lambda,G)$-cover of $Y$ is equivalent to $(\Lambda \times C)/G \to Y$, where $g(\lambda,z)=(\lambda g^{-1},gz)$, for some $G$-cover $C\to Y$. We prove in several propositions that this relation can be extended to smooth, proper families of $(\Lambda,G)$-covers of $Y$ up to an \'{e}tale base change. Finally, in this section, we determine the local analytic form of 
$f:X\to Y\times S$ at the ramification points for smooth, proper families of covers of $Y$. In 
Proposition~\ref{4.52a} this is done for some families parameterized by Hurwitz spaces, the general case is 
treated in Proposition~\ref{4.24f}.
\par
In Section~\ref{s5} we study the Hurwitz spaces $H_n^{\Lambda,W}(Y)$, where $W$ is a finite, irreducible Coxeter group and $\Lambda$ is a $W$-orbit of maximal proper parabolic subgroups of $W$. In the case of Weyl groups $W$ of irreducible root systems $R$ this is equivalent to considering the pairs 
$(\Lambda = W\lambda,W)$, where $\lambda$ is a fundamental weight of $R$. In Theorem~\ref{5.19} we determine when is the Hurwitz space $H_n^{\Lambda,W}(Y)$ a fine moduli variety for the moduli functor 
$\mathcal{H}^{\Lambda,W}_{Y,n}$ of smooth, proper families of $(\Lambda,W)$-covers of $Y$ branched in $n$ points. Similar result is obtained for Galois covers of $Y$ with Galois group $W$ in Theorem~\ref{5.7a}.

\begin{notation}
We assume the base field is $\mathbb{C}$. Algebraic varieties are reduced,  separated, 
possibly reducible schemes of finite type, \emph{points} are closed  points. 
Fiber  products  and 
pullbacks are those defined in the category of schemes over $\mathbb{C}$. A 
cover $f:X\to Z$ of algebraic varieties is  a  finite,  surjective 
morphism. If $Y$ is a smooth, projective, irreducible curve we denote by
$Y^{(n)}$ the $n$-th symmetric power of $Y$ and by 
$Y^{(n)}_{\ast}$ the subset of $Y^{(n)}$ consisting of effective divisors of $Y$ of degree $n$ without 
multiple points. We identify such divisors with their support. If $\Omega \subset Y^{(n)}$,
then $\Omega_{\ast} = \Omega \cap Y^{(n)}_{\ast}$.
Given an algebraic variety $(X,\mathcal{O}_{X})$  
the  canonically 
associated complex space is denoted by $(X^{an},\mathcal{O}_{X^{an}})$ 
\cite{SGA1}. Its  topological  space  is  denoted  by  $|X^{an}|$. 
We assume that the homotopy of paths leaves the end points fixed 
\cite[Chapter~2, \S2]{Mas}. The set of paths homotopic to $\alpha$ is 
denoted by $[\alpha]$. 
The product of the paths $\alpha$ and $\beta$ is denoted  by  $\alpha  \cdot 
\beta$ and it equals the path $\gamma$, where $\gamma(t)=\alpha(2t)$  if 
$t\in [0,\frac{1}{2}]$, $\gamma(t)=\beta(2t-1)$ if  $t\in  [\frac{1}{2},1]$. 
Given a covering space $p:M\to N$ of the topological  space  $N$,  the 
map $p$ is called topological covering map. Lifting a path $\alpha$ of $N$ from
an initial point $z\in M$ the terminal point is denoted by $z\alpha$.
\end{notation}

%%%%%%%%%%%%
\section{Hurwitz spaces of covers with a fixed monodromy group}\label{s2}
\begin{block}\label{2.0}
Throughout the paper $Y$ is a smooth, projective, irreducible curve of genus
$g\geq 0$, $n$ is a positive integer, $G$ is a finite  group,  which  can  be 
generated by $2g+n-1$ elements, $\Lambda$ is a finite set, $|\Lambda|=d$,  on 
which $G$ acts on the right faithfully and transitively,  $\lambda_0$  is  a 
fixed element of $\Lambda$, $G(\lambda_0)=\{g\in G| \lambda_0g=\lambda_0\}$. 
We identify $G$ with its  image  in  the  symmetric  group  $S(\Lambda)\cong 
S_{d}$, where $S(\Lambda)$ acts on $\Lambda$ on the right.
\end{block}
\begin{block}\label{2.2}
Let $X$ be a smooth, projective, irreducible curve and let $f:X\to Y$ be a cover branched in 
$D=\{b_1,\ldots,b_n\}$. Let $y\in Y\setminus D$. Let 
$\overline{U}_{1},\ldots,\overline{U}_{n}$ be embedded closed disks in 
$|Y^{an}|\setminus y$ which are disjoint and such  that  $b_{i}\in U_{i}$  for  
$\forall  i$, where $U_{i}$ is the interior of $\overline{U}_{i}$.
For every $i=1,\ldots,n$ let us choose a path 
$\eta_{i}:I\to  Y^{an}\setminus \cup_{j=1}^{n} U_{j}$  
such  that  $\eta_{i}(0)=y$, 
$\eta_{i}(1)\in  \partial   \overline{U}_{i}$   and   let   
$\gamma_{i}:I\to Y^{an}\setminus D$ be the closed path which  starts  at  
$y$,  travels  along $\eta_{i}$,   then   makes   a   counterclockwise   
loop   along  $\partial \overline{U}_{i}$ and returns back to  $y$  along  
$\eta_{i}^{-}$. The monodromy $m:\pi_1(Y^{an}\setminus D,y)\to S(f^{-1}(y))$ defined by
$x\cdot m([\alpha]) = x\alpha$ for $\forall x\in f^{-1}(y)$ and 
$\forall [\alpha]\in \pi_1(Y^{an}\setminus D,y)$ satisfies the condition
\begin{equation}\label{e2.2}
m([\gamma_{1}])\neq 1, \ldots , m([\gamma_{n}])\neq 1.
\end{equation}
Let $m:\pi_1(Y^{an}\setminus D,y)\to S_d$ be an arbitrary homomorphism and let 
$G=\Imm(m)$.  Suppose  that  $m$  satisfies  Condition~\eqref{e2.2}.  If  one 
chooses in a different way $\overline{U}_{1},\ldots,\overline{U}_{n}$ 
and $\eta_{1},\ldots,\eta_{n}$ so as to satisfy the above conditions, then
for every  $i\in  [1,n]$  the  new  element  $[\gamma'_{i}]$  belongs  to  the 
conjugacy class of $[\gamma_{i}]$ in $\pi_1(Y^{an}\setminus D,y)$, so 
$m([\gamma'_{i}])$ belongs to the conjugacy class of $m([\gamma_{i}])$ in
$G$. Therefore Condition~\eqref{e2.2} for $m$ is independent of  the  choice 
of $\overline{U}_{1},\ldots,\overline{U}_{n}$ and that of $\eta_{1},\ldots,\eta_{n}$.
Abusing notation we will write $\pi_1(Y\setminus D,y)$ instead of $\pi_1(Y^{an}\setminus D,y)$.
\end{block}
\begin{definition}\label{3.1} 
A $G$-cover of $Y$ is a cover $p:C\to  Y$,  where  $C$  is  a  smooth, 
irreducible, projective curve such that $G$ acts faithfully on  the  left  on  $C$  by 
automorphisms of $C$, $p$ is $G$-invariant and $\overline{p}:C/G \to Y$ is an isomorphism.
Two $G$-covers of $Y$, $p:C\to  Y$  and  $p_{1}:C_{1}\to  Y$  are  called 
$G$-equivalent  if  there  exists  a  $G$-equivariant   isomorphism   $f:C\to 
C_{1}$ such that  $p=p_{1}\circ  f$. Let $y\in Y$. A pointed $G$-cover of $(Y,y)$  is  a  couple  
$(p:C\to Y,z)$, where $p:C\to Y$ is a  $G$-cover  unbranched  at  $y$  and 
$z\in p^{-1}(y)$. Two pointed $G$-covers of $(Y,y)$, $(p:C\to  Y,z)$  and  
$(p_{1}:C_{1}\to  Y,z_1)$  are  called 
$G$-equivalent  if  there  exists  a  $G$-equivariant   isomorphism   $f:C\to 
C_{1}$ such that  $p=p_{1}\circ  f$ and $f(z)=z_1$.
\end{definition}
The $G$-equivariant covering isomorphism between two $G$-equivalent $G$-covers of $Y$ is 
unique if and only if the  center  of  $G$  is  trivial, $Z(G)=\{1\}$.
\begin{definition}\label{2.12a}
A cover $f:X\to Y$ is called $(\Lambda,G)$-cover of $Y$ branched in $n$ points if $X$ 
is  a  smooth, irreducible, projective curve, the branch locus $D$ has cardinality $|D|=n$ and 
there exists a point $y\in Y\setminus D$, a bijection $\varepsilon : \Lambda \to f^{-1}(y)$ 
and an epimorphism $m:\pi_1(Y\setminus D,y)\to G$ such that
\begin{equation}\label{e2.12a}
\varepsilon (\lambda m([\alpha])) = \varepsilon (\lambda )\alpha
\quad \text{for}\quad \forall \lambda \in \Lambda,
\forall [\alpha]\in \pi_1(Y\setminus D,y)
\end{equation}
Two $(\Lambda,G)$-covers of $Y$, $f:X\to Y$ and $f_1:X_1\to Y$,  are called equivalent if 
there exists an  isomorphism $h:X\to X_{1}$ such that $f_{1}\circ h=f$.
\end{definition}
The covering isomorphism between two equivalent $(\Lambda,G)$-covers of $Y$ is unique 
if and only if the centralizer of $G$ in $S(\Lambda)$ is trivial, $Z_{S(\Lambda)}(G)=\{1\}$
(cf. Lemma~2.7 and Proposition~2.15 of \cite{K8}).
\begin{block}\label{2.16}
Let $p:C\to Y$ be a $G$-cover branched in $D\subset  Y$,  $|D|=n$. 
Endowing   $C$   and   $Y$   with   the   complex   topologies,
consider the topological covering 
map $p':C'\to Y\setminus D$, where $C'=p^{-1}(Y\setminus D)$,  $p'=p|_{C'}$.
Let $y\in Y\setminus D$ and let $z\in p^{-1}(y)$. Let 
$m_{z}:\pi_1(Y\setminus D,y)\tto G$ be the monodromy epimorphism defined as follows:
$m_{z}([\alpha])=g$ if $gz=z\alpha$. The homomorphism $m_{z}$ satisfies 
Condition~(\eqref{e2.2}) with closed paths based at $y$. The pair 
$(D,m_z)$ is called the \emph{monodromy invariant} of the pointed $G$-cover 
$(p:C\to Y,z)$ of $(Y,y)$. The set 
\begin{equation*}
\begin{split}
H^G_n(Y,y) =  \{(D,m)|& \; D\in  (Y\setminus y)^{(n)}_{\ast}, \;
 m:\pi_1(Y\setminus D,y)\to G \; \text{is surjective}\\
&\text{homomorphism and satisfies Condition\eqref{e2.2}}\}. 
\end{split}
\end{equation*} 
is bijective to the set of $G$-equivalence classes of pointed $G$-covers of $(Y,y)$ branched in $n$ points
by Riemann's Existence Theorem (cf. e.g. \cite[Proposition~1.3]{K1}). The bijection 
associates with every $G$-equivalence class $[p:C\to Y,z]$ its monodromy invariant $(D,m_z)$.
\par
Let $D=\{b_1,\ldots,b_n\}\subset Y\setminus y$,
let $\overline{U}_{1},\ldots,\overline{U}_{n}$ be disjoint 
embedded closed disks in $Y\setminus y$ such  that  $b_{i}\in 
U_{i}$  for  $\forall  i$, where $U_{i}$ is the interior of 
$\overline{U}_{i}$. 
Let  $N_D(U_1,\ldots,U_n)\subset  (Y\setminus  y)^{(n)}_{\ast}$   be   the  
open  neighborhood of $D$ in the complex topology, which consists 
of $E=\{y_{1},\ldots,y_{n}\}$ such that $y_{i}\in U_{i}$ for every $i$.
The inclusion 
$Y\setminus \cup_{i=1}^{n} U_{i}\hookrightarrow Y\setminus 
D$ is a deformation retract, so  for  every  homomorphism 
$m:\pi_1(Y\setminus D,y)\to G$
 and  every  $E\in N_D(U_1,\ldots,U_n)$ there is a unique  homomorphism 
$m(E): \pi_1(Y\setminus E,y)\to G$ such that the following diagram commutes
\begin{equation}\label{e2.16}
\xymatrix{
\pi_1(Y\setminus D,y)\ar[rd]_{m}&
\pi_1(Y\setminus \cup_{i=1}^{n} U_i,y)\ar[l]_{\cong}\ar[r]^{\cong}\ar[d]&
\pi_1(Y\setminus E,y)\ar[dl]^{m(E)}\\
&G
}
\end{equation} 
We denote by 
$N_{(D,m)}(U_1,\ldots,U_n)$ the subset of $H^G_n(Y,y)$
\begin{equation}\label{e2.16bis}
N_{(D,m)}(U_1,\ldots,U_n) = \{(E,m(E))|E\in N_D(U_1,\ldots,U_n)\}
\end{equation}
The set $H^G_n(Y,y)$ has a structure of affine algebraic variety, the map 
$\delta : H^G_n(Y,y) \to (Y\setminus y)^{(n)}_{\ast}$, defined by 
$\delta(D,m)=D$ is an \'{e}tale cover, the sets  $N_{(D,m)}(U_1,\ldots,U_n)$ 
form an open sets basis of the topology  of  $H^G_n(Y,y)^{an}$  and  every 
open  set  \linebreak
$N_D(U_1,\ldots,U_n)\subset  (Y\setminus  y)^{(n)}_{\ast}$   is 
evenly covered with respect to the topological covering map $|\delta^{an}|$:
\begin{equation}\label{e2.16a}
\delta^{-1}(N_D(U_1,\ldots,U_n)) = \bigsqcup_{m}N_{(D,m)}(U_1,\ldots,U_n)
\end{equation}
(cf. \cite[Section~1]{K1}).
\end{block}
%%%
\begin{block}\label{4.1}
Let $N=N_{S(\Lambda)}(G)$ be the normalizer of $G$ in $S(\Lambda)$. Let $D=\{b_1,\ldots,b_n\}\subset Y$. Given 
two points $y_{1}, y_{2}$ in $Y\setminus D$ and epimorphisms 
$m_{1}:\pi_1(Y\setminus D,y_1)\to G$, \linebreak
$m_{2}:\pi_1(Y\setminus D,y_2)\to G$ we write $m_{1}\sim_G m_{2}$ if 
there is a path $\gamma:I\to \linebreak
Y\setminus D$, $\gamma(0)=y_{1}$, 
$\gamma(1)=y_{2}$,   such that 
\(
m_{2}([\alpha]) = m_{1}[\gamma\cdot\alpha\cdot\gamma^{-}]
:= m_{1}^{\gamma}([\alpha])
\) 
for every $[\alpha]\in \pi_1(Y\setminus D,y_2)$. This is a relation of 
equivalence in the set of epimorphisms $\{\pi_1(Y\setminus D,y)\tto G\;|\;y\in Y\setminus D\}$. 
We denote by $\underline{m}$ 
the equivalence class of $m$ with respect to $\sim_G$. Similarly we write 
$m_{1}\sim_N m_{2}$ if there is a path 
$\gamma :I\to Y\setminus D$ with $\gamma(0)=y_{1}$, $\gamma(1)=y_{2}$ and an 
element $\sigma \in N_{S(\Lambda)}(G)$, such that 
$m_{2}([\alpha])=
\sigma m_{1}([\gamma \cdot \alpha \cdot \gamma^{-}]) \sigma^{-1}$ 
for $\forall [\alpha]\in \pi_1(Y\setminus D,y_2)$. This is a relation of equivalence as well. 
We denote by $[m]$ the equivalence class of $m$ with respect to $\sim_N$. 
\par
 Let $p:C\to Y$ be a $G$-cover branched in $D$. Varying $y\in Y$ and $z\in p^{-1}(y)$ one 
obtains a set
$\{m_{z}|z\in p^{-1}(Y\setminus D)\}$ which forms an equivalence 
class with respect to $\sim_G$ in the set of epimorphisms 
$m:\pi_1(Y\setminus D,y)\tto G$, where
$y\in Y\setminus D$. We denote it by $\underline{m}_{p}$.
The pair $(D,\underline{m}_{p})$ is called the \emph{monodromy invariant} of 
$p:C\to Y$. 
The set 
\begin{equation*}
\begin{split}
H^G_n(Y) =  \{& (D,\underline{m})| \; D\in  Y^{(n)}_{\ast}, \;
 m:\pi_1(Y\setminus D,y)\to G \; \text{is surjective}\\
&\text{homomorphism and satisfies Condition\eqref{e2.2}, where } y\in Y\setminus D\}. 
\end{split}
\end{equation*}
is bijective to the set of $G$-equivalence classes of $G$-covers of $Y$ branched in $n$ points
by (cf. e.g. \cite[Proposition~1.5]{K1}). The bijection 
associates with every $G$-equivalence class $[p:C\to Y]$ its monodromy invariant $(D,\underline{m}_{p})$.
\par
Let $f:X\to Y$ be a $(\Lambda,G)$-cover branched in $D$. Let $y\in Y\setminus D$ and 
let $(\varepsilon,m)$ be a pair as in Definition~\ref{2.12a}. Let $y_1\in Y\setminus D$, 
$\varepsilon_1 : \Lambda \overset{\sim}{\lto} f^{-1}(y_1)$, 
 $m_1:\pi_1(Y\setminus D,y_1)\tto G$ have the same property. Then $m_1\in [m]$. Viceversa, every $m_1$ such that
$m_1\in [m]$ is obtained in this way for some bijection between $\Lambda$ and a fiber of $f$ over a point 
in $Y\setminus D$ (cf. \cite[\S~2.16]{K8}). We denote by 
$[m]_f$ the obtained equivalence class with respect to $\sim_N$. The pair $(D,[m]_{f})$ is called the 
\emph{monodromy invariant} of $f:X\to Y$. The set 
\begin{equation*}
\begin{split}
H_n^{\Lambda,G}(Y) =  \{& (D,[m])| \; D\in  Y^{(n)}_{\ast}, \;
 m:\pi_1(Y\setminus D,y)\to G \;\text{is surjective} \\
&\text{homomorphism and satisfies Condition\eqref{e2.2}, where } y\in Y\setminus D\}. 
\end{split}
\end{equation*}
is bijective to the set of equivalence classes of $(\Lambda,G)$-covers of $Y$ branched 
in $n$ points (cf. \cite[Proposition~2.19]{K8}). The bijection 
associates with every equivalence class $[f:X\to Y]$ of $(\Lambda,G)$-covers of $Y$ its 
monodromy invariant $(D,[m]_{f})$.
\end{block}
\begin{example}\label{4.60}
Let $f:X\to Y$ be a cover of degree $d$, branched in $D\subset Y$, $D\neq \emptyset$, with 
full monodromy group, i.e. $\exists y\in Y\setminus D$ such that the monodromy 
$m:\pi_1(Y^{an}\setminus D,y)\to S(f^{-1}(y))$ (cf. \S~\ref{2.2}) is surjective.
Let $\Lambda = \{1,\ldots,d\}$, let $G=S_d$ be the symmetric group which acts on the right 
on $\Lambda$. Let $f^{-1}(y)=\{x_1,\ldots,x_d\}$. Let $\varepsilon: \Lambda \to f^{-1}(y)$ 
be the bijection $\varepsilon(i) = x_i$, $1\leq i\leq d$. It defines a monodromy epimorphism
$m:\pi_1(Y\setminus D,y)\to S_d$: if $[\alpha]\in \pi_1(Y\setminus D,y)$, then $m([\alpha])=\sigma$,
where $x_i\alpha = x_{i\sigma}$, $1\leq i\leq d$. This can be written as 
$\varepsilon(i m([\alpha]) = \varepsilon(i)\alpha$, $\forall i\in \Lambda$. Therefore $f:X\to Y$
is a $(\Lambda,G)$-cover of $Y$. Varying $y\in Y\setminus D$ and the bijection 
$\varepsilon: \{1,\ldots,d\} \to f^{-1}(y)$ we see that the monodromy invariant $[m]_f$ is the set 
of all monodromy epimorphisms obtained from every $y\in Y\setminus D$ and every bijection 
$\varepsilon: \{1,\ldots,d\} \to f^{-1}(y)$.
\par
Let $p:C\to Y$ be the Galois cover with Galois group $G=S_d$ associated with $f:X\to Y$. It is constructed as 
follows. Let $C' \subset X^{d}$, $p':C'\to Y\setminus D$ be the \'{e}tale cover of $Y\setminus D$
\[
C' = \{z = (x_1,\ldots,x_d) | f^{-1}(y) = \{x_1,\ldots,x_d\}, y\in Y\setminus D\},
\]
where $p'(z) = y$, and let $p:C\to Y$ be the associated cover of projective , nonsingular curves.
One defines a left action of $S_d$ on $C$ as the extension of the action of $S_d$ on $C'$ defined by
$\sigma z = \sigma (x_1,\ldots,x_d) = (x_{1\sigma},\ldots,x_{d\sigma})$. The points $z\in C'$ with 
$p(z) = y\in Y\setminus D$ are in one-to-one correspondence with the bijections 
$\varepsilon: \{1,\ldots,d\} \to f^{-1}(y)$, where $x_i = \varepsilon (i)$, $1\leq i\leq d$. Let 
$\sigma = m([\alpha])$. Then 
\[
z\alpha = (x_1,\ldots,x_d)\alpha = (x_{1\sigma},\ldots,x_{d\sigma}) = \sigma z.
\]
Hence $\sigma = m_z([\alpha])$. This shows that $[m]_f = \underline{m}_p$.
\par
The relations $\sim_G$ and $\sim_N$ coincide. In fact, $N = S(\Lambda) = G$. If 
$m_2([\alpha]) = \linebreak
\sigma m_1(\gamma \cdot \alpha \cdot \gamma^{-}) \sigma^{-1}$ for some 
$\sigma \in N$ as above, let $\sigma = m([\gamma_1])$ for some 
$[\gamma_1]\in  \pi_1(Y\setminus D,y_1)$. Then 
$m_2([\alpha]) = m_1((\gamma_1\cdot \gamma) \cdot \alpha \cdot (\gamma_1\cdot \gamma)^{-})$.
Therefore $m_1 \sim_N m_2 \Leftrightarrow m_1 \sim_G m_2$. This shows that 
$H_n^{\Lambda,S_d}(Y) = H_n^{S_d}(Y)$.
\end{example}
\begin{block}\label{4.1aa} 
Let $U(y)\subset H^G_n(Y)$ be the subset 
$\{(D,\underline{m})|y\notin D\}$. One has $H^G_n(Y) = 
\cup_{y\in Y}U(y)$. The set $H^G_n(Y)$  has  a  structure  of  an  algebraic 
variety, every $U(y)$ is an affine open subset and the map 
$H^G_n(Y)\to Y^{(n)}_{\ast}$ defined by $(D,\underline{m})\mapsto D$ is a 
surjective, \'{e}tale, finite morphism \cite[Proposition~6.5]{K7}. 
Let $U_1(y)\subset H_n^{\Lambda,G}(Y)$ be the subset 
$\{(D,[m])|y\notin D\}$. One has 
$H_n^{\Lambda,G}(Y) = \cup_{y\in Y}U_1(y)$. The group 
$N=N_{S(\Lambda)}(G)$ acts on $H^G_n(Y,y)$ for $\forall y\in Y$ by 
$\sigma \ast (D,m) = (D,\sigma m \sigma^{-1})$, where 
$\sigma m \sigma^{-1}([\alpha])=
\sigma m([\alpha]) \sigma^{-1}$ for $\forall [\alpha] \in 
\pi_1(Y\setminus D,y)$. The group $N$ acts on $H^G_n(Y)$ by 
$\sigma \ast (D,\underline{m}) = (D,\underline{\sigma m  \sigma^{-1}})$.  
In fact, if $m_{1}\sim_G m_{2}$ then 
$\sigma m_{1}  \sigma^{-1}\sim_G \sigma m_{2}  \sigma^{-1}$. Every subset 
$U(y)$ is $N$-invariant.
\end{block}
%%%%%
\begin{lemma}\label{4.3}
Let $N=N_{S(\Lambda)}(G)$ be the normalizer of $G$ in $S(\Lambda)$.
Let $Z_{S(\Lambda)}(G)=\{\sigma \in S(\Lambda)|
\sigma g\sigma^{-1} =g\; \text{for}\; \forall g\in G\}$ and let 
$\overline{N}=N/(Z_{S(\Lambda)}(G)\cdot G)$. The following properties hold.
\par
(i) The map $q:H^G_n(Y)\to H_n^{\Lambda,G}(Y)$ given by 
$(D,\underline{m})\mapsto (D,[m])$ is $N$-invariant, $H_n^{\Lambda,G}(Y)$ is 
bijective to $H^G_n(Y)/N$ and $U_1(y)$ is bijective to $U(y)/N$ for 
$\forall y\in Y$. 
\par
(ii) Let $y\in Y$. The map $\nu_{1}:H^G_n(Y,y)\to U_1(y)$ given by 
$(D,m)\mapsto (D,[m])$ is $N$-invariant and $U_1(y)$ is bijective to 
$H^G_n(Y,y)/N$. The induced action of the quotient 
$N/Z_{S(\Lambda)}(G)$ on $H^G_n(Y,y)$ is without fixed points.
\par
(iii) Let $\sigma \in N$. Then $\sigma \ast (D,\underline{m}) =
(D,\underline{m})$ if and only if $\sigma \in 
Z_{S(\Lambda)}(G)\cdot G$. The action of $\overline{N}$ on 
$H^G_n(Y)$, induced by that of $N$, is without fixed  points.
\par
(iv) $Z_{S(\Lambda)}(G)=\{1\}$ if and only if $Z(G)=\{1\}$ and 
$N/G$ acts without fixed points on $H^G_n(Y)$.
\end{lemma}
\begin{proof}
(i) This follows from the definitions of $\sim_G$ and $\sim_N$.
\par
(ii) If $(D,m_{1})=\sigma \ast (D,m) = (D,\sigma m\sigma^{-1})$ for some 
$\sigma \in N_{S(\Lambda)}(G)$, then \linebreak
$m\sim_N m_{1}$. Viceversa, let 
$m:\pi_1(Y\setminus D,y)\tto G$ and $m_{1}:\pi_1(Y\setminus D,y)\tto G$ 
satisfy $m\sim_N m_{1}$. There is a path $\gamma :I\to Y\setminus D$ with 
$\gamma(0)=y=\gamma(1)$ and an element $\sigma \in  N_{S(\Lambda)}(G)$  such 
that $m_{1}([\alpha])=\sigma m([\gamma\cdot \alpha \cdot \gamma^{-}])\sigma^{-1}$ for 
$\forall [\alpha]\in \pi_1(Y\setminus D,y)$. Let $g = m([\gamma])\in G$. 
Then $m_{1}([\alpha])=(\sigma g)m([\alpha])(\sigma g)^{-1}$, so 
$(D,m_{1})=(\sigma g)\ast (D,m)$. 
\par
(iii) Let $(D,\underline{m})\in H^G_n(Y)$, where 
$m:\pi_1(Y\setminus D,y_0)\tto G$ is an epimorphism, and 
$y_{0}\in Y\setminus D$. Let $\sigma = \sigma_{1} g$, where 
$\sigma_{1}\in Z_{S(\Lambda)}(G)$ and $g\in G$. Let $g=m([\gamma])$.
Then $\sigma m([\alpha])\sigma^{-1} = 
m([\gamma\cdot\alpha \cdot \gamma^{-}])$ for 
$\forall [\alpha]\in \pi_1(Y\setminus D,y_0)$, so 
$\sigma \ast (D,\underline{m}) = (D,\underline{m})$. Viceversa, let 
$\sigma \in N$ and let $\sigma \ast (D,\underline{m}) =  (D,\underline{m})$. 
Then $\sigma m\sigma^{-1}\sim_G m$, so there is a loop $\gamma$ in 
$Y\setminus D$ based at $y_{0}$, such that 
$\sigma m([\alpha])\sigma^{-1} = m([\gamma \cdot \alpha \cdot \gamma^{-}])$ 
for $\forall [\alpha]\in \pi_1(Y\setminus D,y_0)$. Let $g=m([\gamma])$. Then 
$g^{-1}\sigma \in Z_{S(\Lambda)}(G)$ since $m$ is an epimorphism. Therefore 
$\sigma \in Z_{S(\Lambda)}(G)\cdot G$. This imples that $\overline{N}$  acts 
on $H^G_n(Y)$ without fixed points.
\par
(iv) $Z_{S(\Lambda)}(G)=\{1\}$ if and only if $Z_{S(\Lambda)}(G)\subset G$ and 
$Z(G)=\{1\}$. By (iii) this implies (iv).
\end{proof}
%%%%
\begin{proposition}\label{4.5}
The set $H_n^{\Lambda,G}(Y)$ can be endowed with a structure of an  algebraic 
variety which has the following properties.
\par
(i) The map $q:H^G_n(Y)\to H_n^{\Lambda,G}(Y)$ defined by 
$(D,\underline{m})\mapsto (D,[m])$ is an \'{e}tale Galois cover with  Galois 
group isomorphic to 
$\overline{N}=N_{S(\Lambda)}(G)/(Z_{S(\Lambda)}(G)\cdot G)$. 
\par
(ii) The map $H_n^{\Lambda,G}(Y)\to Y^{(n)}_{\ast}$ defined by 
$(D,[m])\mapsto D$ is a surjective, \'{e}tale, finite morphism.
\par 
(iii) For every $y\in Y$ the set
$U_1(y)$ is an affine open subset of $H_n^{\Lambda,G}(Y)$  and the map 
$\nu_{1}:H^G_n(Y,y)\to U_1(y)$ defined by $\nu_{1}(D,m)=(D,[m])$ is 
an \'{e}tale Galois cover with Galois group isomorphic to 
$N_{S(\Lambda)}(G)/Z_{S(\Lambda)}(G)$. 
\par
(iv) $H_n^{\Lambda,G}(Y)$ is a quasiprojective variety. If 
$Y\cong \mathbb{P}^{1}$, it is an affine variety.
\end{proposition}
\begin{proof}
Let $y\in Y$. The action of $N$ on $H^G_n(Y,y)$ defined by 
$\sigma \ast (D,m) = (D,\sigma m\sigma^{-1})$ is an action by covering
automorphisms of the \'{e}tale cover 
$\delta :H^G_n(Y,y)\to (Y\setminus y)^{(n)}_{\ast}$ defined by 
$\delta (D,m) = D$ (cf. \cite[Proposition~4.8]{K8}). Restricting to 
$G \trianglelefteq N$ the quotient 
$H^G_n(Y,y)/G$ is  isomorphic  to  $U(y)$  \cite[Proposition~6.5]{K7}.  The 
induced action of $N$ on $U(y)$ is the one defined in \S~\ref{4.1aa}. Since 
$H^G_n(Y,y)=\cup_{y\in Y}U(y)$ is an open affine covering of  the  algebraic 
variety  $H^G_n(Y)$  the  group  $N$  acts   on   $H^G_n(Y)$   by   covering 
automorphisms of the \'{e}tale cover  $H^G_n(Y)\to  Y^{(n)}_{\ast}$.  Let  us 
define a structure of an algebraic variety on  $H_n^{\Lambda,G}(Y)$  as  the 
quotient algebraic variety  $H^G_n(Y)/N$  (cf.  \cite[Chapter~3  \S~3]{Se}). 
Then (ii) holds and (i) holds by Lemma~\ref{4.3}. For every $y\in Y$, 
$U_1(y)\cong U(y)/N = U(y)/\overline{N}$ is an affine open subset of 
$H_n^{\Lambda,G}(Y)$. One has 
$U_1(y)\cong (H^G_n(Y,y)/G)/(N/G) \cong H^G_n(Y,y)/N$, so (iii) holds,
 taking into account Lemma~\ref{4.3}(ii). Part (iv) is proved  in  the  same 
way as Proposition~1.9 of \cite{K1}.
\end{proof}
%%%%%
\begin{block}\label{4.7}
Let $y\in Y$. For every epimorphism $m:\pi_1(Y\setminus D,y)\to  G$  let 
us denote by $\{m^{N}\}$ the orbit 
$\{\sigma m\sigma^{-1}\}_{\sigma \in N_{S(\Lambda)}(G)}$. The map 
$H^G_n(Y,y)/N\to  U_1(y)$  given  by  $(D,m^{N})\mapsto   (D,[m])$   is   an 
isomorphism by Proposition~\ref{4.5}(iii). It induces a homeomorphism 
$|H^G_n(Y,y)^{an}|/N\overset{\sim}{\lto} |U_1(y)^{an}|$ 
(cf. \cite[Lemma~2.5]{K7}), therefore $|U_1(y)^{an}|$ has  a  neighborhood 
basis consisting of the open sets (cf. \S~\ref{2.16})
\begin{equation}\label{e4.7}
\begin{split}
N_{(D,m^{N})}(U_1,\ldots,U_n) &=
\nu_1(N_{(D,m)}(U_1,\ldots,U_n))\\
&=\{(E,m(E)^{N})| E\in N_D(U_1,\ldots,U_n)\}.
\end{split}
\end{equation}
The \'{e}tale cover 
$\delta :H^G_n(Y,y)\to (Y\setminus y)^{(n)}_{\ast}$ given by 
$\delta (D,m)= D$  is a composition of the \'{e}tale Galois 
cover $\nu_{1}:H^G_n(Y,y)\to U_1(y)$ and the 
\'{e}tale cover $\delta_{2}:U_1(y)\to (Y\setminus y)^{(n)}_{\ast}$
 given by $\delta_{2}(D,[m])=D$. The associated continuous maps 
$|\nu_{1}^{an}|$ and $|\delta_{2}^{an}|$ are topological covering  maps.  
Acting on $|H^G_n(Y,y)^{an}|$ the group $N$ permutes the connected components
of $\delta^{-1}(N_D(U_1,\ldots,U_n))$ (cf. \eqref{e2.16a}), since 
$\sigma \ast N_{(D,m)}(U_1,\ldots,U_n) = N_{(D,\sigma m \sigma^{-1})}(U_1,\ldots,U_n)$,
so every $N_{D}(U_1,\ldots,U_n)$ is evenly covered by $|\delta_{2}^{an}|$:
\begin{equation}\label{e4.8}
\delta_{2}^{-1}(N_D(U_1,\ldots,U_n)) = 
\bigsqcup_{m^{N}} N_{(D,m^{N})}(U_1,\ldots,U_n).
\end{equation}
\end{block}
\begin{proposition}\label{4.39}
Let $p:C\to Y$ be a  $G$-cover  with  branch  locus  $D\in  Y^{(n)}_{\ast}$. 
Consider the action of $G$ on $\Lambda \times C$ defined by 
$g(\lambda,z)=(\lambda g^{-1},gz)$. Let $X=(\Lambda \times C)/G 
:= \Lambda \times^{G}C$. Let $\pi : \Lambda \times C\to X$ be  the  quotient 
morphism and let $f:X\to Y$ be the morphism defined by 
$f(\pi(\lambda,z))=p(z)$. Then $f:X\to Y$ is a  $(\Lambda,G)$-cover  of  $Y$ 
whose branch locus equals  $D$.  If  $(D,\underline{m})$  is  the  monodromy 
invariant of $p:C\to Y$, where $m:\pi_1(Y\setminus D,y_0)\tto G$, 
$y_0\in Y\setminus D$, then $(D,[m])$ is the monodromy invariant of 
$f:X\to Y$. Viceversa, for every $(\Lambda,G)$-cover $f:X\to Y$ with 
branch locus $D\in Y^{(n)}_{\ast}$ there exists a $G$-cover $p:C\to Y$  with 
the same branch locus $D\in Y^{(n)}_{\ast}$, such that $f$ is equivalent to 
$\Lambda \times^{G}C\to Y$. A $G$-cover  $p_{2}:C_{2}\to  Y$  has  the  same 
property if and only if its monodromy invariant equals 
$\sigma \ast (D,\underline{m})$ for some 
$\sigma \in N_{S(\Lambda)}(G)$. The set of $G$-equivalence classes of 
$G$-covers of $Y$ with this property has cardinality 
$|N_{S(\Lambda)}(G)/(Z_{S(\Lambda)}(G)\cdot G)|$. 
\end{proposition}
%%%%%%%%%%
\begin{proof}
Let $\lambda_{0}\in \Lambda$ and let 
$H=G(\lambda_{0})=\{g\in G|\lambda_{0}g=\lambda_{0}\}$. The surjective 
morphism $C\to \Lambda \times^{G}C$ given by  $z\mapsto  \pi(\lambda_{0},z)$ 
induces an isomorphism 
$C/H  \overset{\sim}{\lto}\Lambda  \times^{G}C$,  so  $X$   is   a   smooth, 
projective, irreducible curve. Let $y_{0}\in Y\setminus D$, let 
$z_{0}\in p^{-1}(y_{0})$ and let 
$m=m_{z_{0}}:\pi_1(Y\setminus D,y_0)\tto G$ (cf. \S~\ref{2.16}). Consider the map 
$\varepsilon :\Lambda \to f^{-1}(y_{0})$ defined by 
$\varepsilon (\lambda)=\pi(\lambda,z_{0})$. It is bijective since 
$G$ acts on $p^{-1}(y_{0})$ without fixed points. Let $\lambda\in \Lambda$, 
let $\alpha :I\to Y\setminus D$ be a loop based at $y_{0}$ and let 
$g=m([\alpha])$. Let $C'=p^{-1}(Y\setminus D)$. Lifting $\alpha$ in 
$\Lambda\times C'$ with initial point $(\lambda,z_{0})$ the end point is 
$(\lambda,z_{0}\alpha) = (\lambda,gz_{0})$. Hence
\[
\varepsilon (\lambda)\alpha = \pi(\lambda,z_{0}\alpha) = 
\pi(\lambda,gz_{0}) = \pi(\lambda g,z_{0}) = 
\varepsilon(\lambda m([\alpha])).
\]
Let $y\in Y\setminus D$ and let $z\in p^{-1}(y)$. The map 
$\Lambda  \to  f^{-1}(y)$  defined  by  $\lambda  \mapsto  \pi(\lambda,z)$  is 
bijective, so $f$ is unbranched at every $y\in Y\setminus D$. The  monodromy 
homomorphism $m=m_{z_{0}}$ satisfies Condition~\eqref{e2.2}, so every 
$[\gamma_{i}]$ acts on the fiber $f^{-1}(y_0)$ as a nontrivial  permutation, 
$i=1,\ldots,n$. Therefore the branch locus of  $f:X\to  Y$  equals  $D$.  We 
conclude that the pair $(\varepsilon,m)$ satisfies the conditions of 
Definition~\ref{2.12a} with $y=y_0$,  so  $f:X\to  Y$  is  a   $(\Lambda,G)$-cover   with 
monodromy invariant $(D,[m])$.
\par
Let $f:X\to Y$ satisfy the conditions of Definition~\ref{2.12a} for some 
$y_{0}\in Y\setminus D$ with $\varepsilon :\Lambda \to f^{-1}(y_0)$ and 
$m:\pi_1(Y\setminus D,y_0)\tto G\subset  S(\Lambda)$.  The  epimorphism  $m$ 
satisfies Condition~\eqref{e2.2} with $y=y_{0}$ since the branch locus of  $f$ 
equals $D$. By Riemann's Existence Theorem there exists a $G$-cover 
$p:C\to Y$ with branch locus equal to $D$ and a point 
$z_{0}\in p^{-1}(y_{0})$ such that $m=m_{z_{0}}$ (see e.g. \cite[Proposition~1.3]{K1}). 
Let $f_{1}:\Lambda \times^{G}C\to Y$ be as above and let 
$\varepsilon_{1}:\Lambda \to f_{1}^{-1}(y_0)$ be the bijection defined by 
$\varepsilon_{1}(\lambda)=\pi(\lambda,z_{1})$. Then 
$\varepsilon_{1}\circ \varepsilon^{-1} :f^{-1}(y_0)\to f_{1}^{-1}(y_0)$ is a 
$\pi_1(Y\setminus D,y_0)$-equivariant bijection, therefore $f$ is equivalent 
to $f_{1}$.
\par
Let $p_{2}:C_{2}\to Y$ be a $G$-cover such that $f:X\to Y$ is equivalent to \linebreak
$f_{2}:\Lambda \times^{G}C_{2}\to Y$.  Then  the  branch  locus  of  $p_{2}$ 
equals $D$. Let $z_{2}\in p_{2}^{-1}(y_{0})$, let $m_{2}=m_{z_{2}}$ and 
let $\varepsilon_{2}:\Lambda \to f_{2}^{-1}(y_{0})$ be the bijection 
defined by $\varepsilon_{2}(\lambda)=\pi(\lambda,z_{2})$. Applying 
\cite[Lemma~2.7]{K8} to $f:X\to Y$ and 
$f_{2}:\Lambda \times^{G}C_{2}\to Y$ we obtain that 
$m_{2}=\sigma m \sigma^{-1}$ for some $\sigma \in N_{S(\Lambda)}(G)$. 
Therefore $(D,\underline{m}_{2})=\sigma \ast (D,\underline{m})$.  Viceversa, 
suppose the monodromy invariant $(D,\underline{m}_{2})$ of some $G$-cover 
$p_{2}:C_{2}\to Y$ equals 
$\sigma \ast (D,\underline{m})$ for some 
$\sigma \in N_{S(\Lambda)}(G)$. Then 
$\sigma m \sigma^{-1}\in \underline{m}_{2}$, hence 
$\sigma m \sigma^{-1}=m_{z_{2}}$ for some $z_{2}\in p_{2}^{-1}(y_{0})$. 
Applying \cite[Lemma~2.7]{K8} to $(\varepsilon,m)$ and the pair 
$(\varepsilon_{2},m_{z_{2}})$, constructed above, we conclude that 
$f:X\to Y$ is equivalent to $f_{2}:\Lambda \times^{G}C_{2}\to Y$. 
The last statement of the proposition follows from 
Lemma~\ref{4.3}(iii).
\end{proof}

\section{Smooth families of covers with a fixed monodromy group}\label{s3}
\begin{definition}\label{2.15}
Let $X$, $\mathcal{C}$ and $S$ be algebraic varieties.
\par
(i) A morphism $f:X\to Y\times S$ is called a smooth family of covers of  $Y$ 
branched in $n$ points if: $\pi_{2}\circ f: X\to S$ is a proper,  smooth 
morphism, for every $s\in S$ the fiber $X_{s}$ is irreducible and 
$f_s:X_s\to Y$ is a cover branched in $n$ points. Two families 
of this type $f_{1}:X_{1}\to Y\times S$ and $f_{2}:X_{2}\to Y\times  S$  are 
called equivalent if there exists an  isomorphism  $h:X_{1}\to  X_{2}$  such 
that $f_{1}=f_{2}\circ h$. 
\par
(ii) If, furthermore, $f_s:X_s\to Y$ is a $(\Lambda,G)$-cover for  $\forall  s\in 
S$ the morphism $f:X\to Y\times S$ is called a smooth family of 
$(\Lambda,G)$-covers of $Y$ branched in $n$ points.
\par
(iii) A morphism $p:\mathcal{C}\to Y\times S$ is called a 
smooth, proper family of $G$-covers of $Y$ branched in  $n$  points
if it satisfies the conditions of (i), the group 
$G$ acts on $\mathcal{C}$ on the left by automorphisms,
$p:\mathcal{C}\to Y\times S$ is $G$-invariant, and for $\forall s\in  S$  the 
action of $G$ on $\mathcal{C}_{s}$ is faithful and
$\overline{p}_{s}:\mathcal{C}_{s}/G \to Y\times \{s\}$ is an isomorphism.
Two families 
of this type $p_{1}:\mathcal{C}_{1}\to Y\times S$ and $p_{2}:\mathcal{C}_{2}\to Y\times  S$  
are called $G$-equivalent if there exists a $G$-equivariant  isomorphism  
$h:\mathcal{C}_{1}\to  \mathcal{C}_{2}$  such 
that $p_{1}=p_{2}\circ h$. 
\par
(iv) Let $y_0\in Y$. Suppose that the families of (i), (ii) and (iii) have the property that for every 
$s\in S$ the cover $f_s:X_s\to Y\times \{s\}$ (resp. $p_s:\mathcal{C}_s\to Y\times \{s\}$)
is unbranched at $(y_{0},s)$ and there exists a morphism $\eta:S\to X$ (resp. $\zeta :S\to \mathcal{C}$)
such that $\eta(s)\in f^{-1}(y_0,s)$ (resp. $\zeta(s)\in p^{-1}(y_0,s)$) for every $s\in S$. The pair 
$(f:X\to Y\times S,\eta)$ (resp. ($p:\mathcal{C}\to Y\times S,\zeta)$) is called a smooth, proper family 
of covers (resp. ($\Lambda,G)$-covers, $G$-covers) of $(Y,y_0)$ branched in $n$ points. The equivalence
of two families of this type requires the additional condition that $h\circ \eta_1=\eta_2$ 
(resp. $h\circ \zeta_1=\zeta_2$).
\end{definition}
%%%%%%%%%%%%
\begin{proposition}\label{3.45}
Let $p:\mathcal{C}\to Y\times S$ be a smooth, proper family of $G$-covers of 
$Y$ branched in $n$ points.
Consider the left action of $G$ on $\Lambda \times \mathcal{C}$ defined by 
$g(\lambda,z)=(\lambda g^{-1},gz)$. Let 
$X=(\Lambda \times \mathcal{C})/G := \Lambda \times^G \mathcal{C}$,
let $\pi:\Lambda \times \mathcal{C}\to X$ be the quotient map and let 
$f:X\to Y\times S$ be the map $f(\pi(\lambda,z))=p(z)$. Then 
$f:X\to Y\times S$ is a smooth, proper family of $(\Lambda,G)$-covers of $Y$. 
The branch loci of $p$ and $f$ coincide.
For every $s\in S$ if $(D_s,\underline{m}_s)$ is the monodromy invariant of 
$p_s:\mathcal{C}_s\to Y$, where $m_s:\pi_1(Y\setminus D_s, y)\tto G$, 
$y\in Y\setminus D_s$, then $(D_s,[m_s])$ is the monodromy invariant of 
the $(\Lambda,G)$-cover $f_s:X_s\to Y$.
\end{proposition}
\begin{proof}
By \cite[Proposition~3.10]{K8} $f:X\to Y\times S$ is a smooth, proper family of $(\Lambda,G)$-covers of $Y$ and the branch loci of $p$ and $f$ coincide. For every 
$s\in S$ the scheme-theoretical fiber $X_{s}$ is isomorphic to the quotient 
$(\Lambda \times \mathcal{C}_{s})/G$, since  formation  of  quotients  by  $G$ 
commutes with base change (cf. \cite[Prop. A.7.1.3]{KM}). The statement about the 
monodromy invariant of $f_s:X_s\to Y$ follows from Proposition~\ref{4.39}.
\end{proof}
%%%%%%%%%%%
Our next goal is to construct, provided $Z_{S(\Lambda)}(G)=\{1\}$, a smooth, 
proper family of $(\Lambda,G)$-covers of $Y$ branched in $n$ points 
$\phi : \mathcal{X}\to Y\times H_n^{\Lambda,G}(Y)$, such that for every 
$(D,[m])\in H_n^{\Lambda,G}(Y)$ the fiber 
$\phi_{(D,[m])} : \mathcal{X}_{(D,[m])}\to Y$ has monodromy invariant 
$(D,[m])$. 
%%%%%%%%
\begin{block}\label{4.14}
We need some results contained in \cite{K7}. Let $y_0\in Y$.
A smooth, proper family of pointed $G$-covers of $(Y,y_0)$ branched in $n$ points,
$(p:\mathcal{C}(y_0)\to  Y\times  H^G_n(Y,y_0),\zeta)$
 was constructed in \cite[Theorem~3.20]{K7}. 
It  has  the  property that for every $(D,m)\in H^G_n(Y,y_0)$ the monodromy invariant of 
$(p_{(D,m)}:  \mathcal{C}(y_0)_{(D,m)}\to  Y,\zeta(D,m))$  
equals $(D,m)$ (cf. \S~\ref{2.16}). It was proved in \cite[Theorem~5.5]{K7} that this 
family is universal for the smooth, proper families of pointed $G$-covers of $(Y,y_0)$ 
branched in $n$ points parameterized by algebraic varieties.
\par
Suppose the group 
$G$ has trivial center: $Z(G)=\{1\}$. 
A smooth, proper family of $G$-covers of $Y$ branched in $n$ points,
$\pi : \mathcal{C}\to Y\times H^G_n(Y)$ was constructed in \cite[Theorem~6.14]{K7}. 
It  has  the  property that for every $(D,\underline{m})\in H^G_n(Y)$ the monodromy invariant of 
$\pi_{(D,\underline{m})}:  \mathcal{C}_{(D,\underline{m})}\to  Y$  
equals $(D,\underline{m})$ and it was proved in \cite[Theorem~7.4]{K7} 
that this family is universal for the smooth, proper families of $G$-covers of $Y$ 
branched in $n$ points parameterized by algebraic varieties.
\par
Let $\mathcal{C}[y]=\pi^{-1}(Y\times U(y))$. One has 
$\mathcal{C}=\cup_{y\in Y}\mathcal{C}[y]$. In 
\cite[Proposition~6.6]{K7}, for every $y_0\in Y$, a second left action of 
$G$ on $\mathcal{C}(y_0)$ was constructed, called the $\ast$-action. It is  an 
action by covering automorphisms of the cover 
$\mathcal{C}(y_0)\to Y\times (Y\setminus y_0)^{(n)}_{\ast}$.
The morphism $p:\mathcal{C}(y_0)\to  Y\times  H^G_n(Y,y_0)$ is $G$-equivariant
with respect to the $\ast$-action and the free action of $G$ on $Y\times  H^G_n(Y,y_0)$
defined by $h\ast (y,(D,m))=(y,(D,hmh^{-1}))$. The $\ast$-action 
commutes with the action of $G$ of 
$\mathcal{C}(y_0)$ as the Galois group of the cover 
$p: \mathcal{C}(y_0)\to Y\times H^G_n(Y,y_0)$.
Furthermore a morphism $\kappa:\mathcal{C}(y_0)\to \mathcal{C}[y_0]$
invariant with respect to the $\ast$-action of $G$ was constructed,
which fits in the 
following commutative diagram of morphisms 
\begin{equation}\label{e4.16}
\xymatrix{
\mathcal{C}(y_0)\ar[r]^-{\kappa}\ar[d]_-{p}&\mathcal{C}[y_0]
\ar[d]^-{\pi}\\
Y\times H^G_n(Y,y_0)\ar[r]^-{id\times \nu}&Y\times U(y_0)
}
\end{equation}
where the horizontal morphisms induce isomorphisms between the quotients 
of the domains and the codomains (cf. \cite[Lemma~6.13]{K7}).
\par
The branch 
locus of $\pi$ is 
$\underline{B}=\{(y,(D,\underline{m}))|y\in D\}$. The Zariski open, dense subset 
$\mathcal{C}'=\pi^{-1}(Y\times H^G_n(Y)\setminus \underline{B})$ may be identified  
with the set 
\begin{equation}\label{e4.14}
\begin{split}
\mathcal{C}' = \{&(y,D,m)|D\in Y^{(n)}_{\ast}, y\in Y\setminus D,\\
&m:\pi_1(Y\setminus D,y)\tto G\quad \text{satisfies Condition}~\eqref{e2.2}\}
\end{split}
\end{equation}
The restriction of $\pi$ on $\mathcal{C}'$ is the map 
$\pi': \mathcal{C}'\to Y\times H^G_n(Y)\setminus \underline{B}$ given by 
$\pi'(y,D,m)=(y,(D,\underline{m}))$ and the action of $G$ on  $\mathcal{C}'$ 
is given by $g(y,D,m)=(y,D,gmg^{-1})$. Let $(y,D,m)\in \mathcal{C}'$,
$D=\{b_1,\ldots,b_n\}$. Let 
$\overline{U},  \overline{U}_{1},\ldots   ,\overline{U}_{n}$   be   disjoint 
embedded  closed  disks  in  $Y$   with   interiors   $U,U_{1},\ldots,U_{n}$ 
respectively, such that $y\in U$, $b_{i}\in U_{i}$, $i=1,\ldots,n$. Let 
\begin{equation}\label{e4.14a}
\begin{split}
N_{(y,D,m)}(U,U_1,\ldots,U_n) =
\{&(z,E,m(E)^{\tau})|z\in U, E\in N_D(U_1,\ldots,U_n),\\
&\tau:I\to U, \tau(0)=y, \tau(1)=z\}.
\end{split}
\end{equation}
Varying the embedded disks $U\ni y$, $U_{i}\ni  b_{i}$,  $i=1,\ldots,n$  one 
obtains a neighborhood basis of $(y,D,m)$ in the topological space 
$|\mathcal{C'}^{an}|$ \cite[\S~6.10]{K7}. 
\end{block}
%%%%%%%%%
\begin{proposition}\label{4.15}
Suppose $Z(G)=\{1\}$. Let $\tilde{\mathcal{X}} = \Lambda \times^G \mathcal{C}$
and let 
\begin{equation}\label{e4.15}
 \psi : \tilde{\mathcal{X}}\to Y\times H^G_n(Y)
\end{equation}
be the smooth, proper family of $(\Lambda,G)$-covers of $Y$ 
branched in $n$ points obtained from 
$\pi : \mathcal{C}\to Y\times H^G_n(Y)$ as in Proposition~\ref{3.45}.
The variety $\tilde{\mathcal{X}}$ is smooth. 
For every $(D,\underline{m})\in H^G_n(Y)$, the fiber 
$\psi_{(D,\underline{m})}  :  \tilde{\mathcal{X}}_{(D,\underline{m})}\to  Y$ 
has monodromy invariant $(D,[m])$. 
\end{proposition}
\begin{proof}
One applies Proposition~\ref{3.45} to $\pi : \mathcal{C}\to Y\times H^G_n(Y)$.
The composition of smooth morphisms 
$\tilde{\mathcal{X}}\to H^G_n(Y)\to \Spec \mathbb{C}$ is smooth, so $\tilde{\mathcal{X}}$
is a smooth variety.
\end{proof}
%%%%%%%%%%
\begin{lemma}\label{4.20}
Let $Z(G)=\{1\}$. Let $N=N_{S(\Lambda)}(G)$. Let 
$\pi:\mathcal{C}\to Y\times H^G_n(Y)$ be the universal family of 
$G$-covers of $Y$ branched in $n$ points (cf. \S~\ref{4.14}). Consider 
the left action of $N$ on $\mathcal{C}'$ defined by 
$\sigma (y,D,m)=(y,D,\sigma m \sigma^{-1})$. This is an action  by  covering 
automorphisms of the composed \'{e}tale cover 
\begin{equation}\label{e4.20}
\mathcal{C}' \overset{\pi'}{\lto} Y\times H^G_n(Y)\setminus \underline{B}
 \lto Y\times Y^{(n)}_{\ast}\setminus A,
\end{equation}
where $A=\{(y,D)|y\in D\}$, and it can be  uniquely  extended  to  a 
left action of $N$ by covering automorphisms of the composed cover 
\begin{equation}\label{e4.20a}
\mathcal{C} \overset{\pi}{\lto} Y\times H^G_n(Y) 
\overset{id\times \delta}{\lto}Y\times Y^{(n)}_{\ast}.
\end{equation}
The restriction of this action to the normal subgroup $G \trianglelefteq N$ 
coincides with the action of $G$ as the Galois group of the Galois cover 
$\pi : \mathcal{C}\to Y\times H^G_n(Y)$. The morphism 
$\pi : \mathcal{C}\to Y\times H^G_n(Y)$ is $N$-equivariant with  respect  to 
the action of $N$ on $Y\times H^G_n(Y)$ defined by 
$\sigma \ast (y,(D,\underline{m}))= 
(y,(D,\underline{\sigma m\sigma^{-1}}))$ (cf. Proposition~\ref{4.5}).
\end{lemma}
\begin{proof}
Let $\sigma \in N$. Let $(y,D,m)\in \mathcal{C}'$. One has 
(cf. \eqref{e4.14a})
\[
\sigma N_{(y,D,m)}(U,U_1,\ldots,U_n) =
N_{(y,D,\sigma m \sigma^{-1})}(U,U_1,\ldots,U_n).
\]
Therefore $z\mapsto \sigma z$ is a covering map of 
$\mathcal{C}'\to Y\times Y^{(n)}_{\ast}\setminus A$, which is a 
homeomorphism of $|\mathcal{C}'^{an}|$ (cf. \S~\ref{4.14}). 
By \cite[Corollary~4.5]{K7} the group $N$ acts on $\mathcal{C}'$ by 
covering automorphisms of the \'{e}tale cover 
$\mathcal{C}'\to Y\times Y^{(n)}_{\ast}\setminus A$. 
Let $H$ be a connected component of $H^G_n(Y)$. Let 
$\mathcal{C}'_{H}=\pi'^{-1}(Y\times H\setminus \underline{B})$. This 
open subset of $\mathcal{C}'$ is irreducible, 
$\mathcal{C}_{H}=\pi^{-1}(Y\times H)$ is the normalization of $Y\times H$ in 
the field of rational functions $\mathbb{C}(\mathcal{C}'_{H})$ and 
$\mathcal{C}_{H}$ is smooth (cf. \cite[Section~6]{K7}). Given 
$\sigma \in N$ the map $z\mapsto \sigma z$ defines an isomorphism 
$\mathcal{C}'_{H}\overset{\sim}{\lto}\mathcal{C}'_{\sigma \ast  H}$.  Pasing 
to the normalizations in the fields $\mathbb{C}(\mathcal{C}'_{H})$ and 
$\mathbb{C}(\mathcal{C}'_{\sigma \ast  H})$  respectively  this  isomorphism 
extends in a unique way to an isomorphism 
$\mathcal{C}_{H}\overset{\sim}{\lto}\mathcal{C}_{\sigma   \ast   H}$.   This 
defines an action of $N$ on $\mathcal{C}$ by covering automorphisms of 
the cover $\mathcal{C}\to Y\times Y^{(n)}_{\ast}$. One has 
for $\forall (y,D,m)\in \mathcal{C}'$ and $\forall \sigma \in N$
\begin{equation*}
\pi'(\sigma (y,D,m)) = (y,(D,\underline{\sigma m \sigma^{-1}})) = 
\sigma \ast (y,(D,\underline{m})).
\end{equation*}
Therefore $\pi:\mathcal{C}\to Y\times H^G_n(Y)$ is $N$-equivariant. The last 
statement of the lemma follows from the definition of the action of $G$ on 
$\mathcal{C}$ (cf. \cite[\S~6.12]{K7}).
\end{proof}
%%%%%%%%%
\begin{theorem}\label{4.22}
Let $Z_{S(\Lambda)}(G)=\{1\}$. Let $N=N_{S(\Lambda)}(G)$. Let 
$\pi:\mathcal{C}\to Y\times H^G_n(Y)$ be the universal family of 
$G$-covers of $Y$ branched in $n$ points. Consider the action of 
$N$ on $\Lambda \times\mathcal{C}$ defined by 
$\sigma (\lambda,z)=(\lambda \sigma^{-1},\sigma z)$ and the action of 
$N$ on $Y\times H^G_n(Y)$ defined by 
$\sigma \ast (y,(D,\underline{m}))=
(y,(D,\underline{\sigma m \sigma^{-1}}))$. Let 
$\mathcal{X} = (\Lambda \times \mathcal{C})/N :=
\Lambda \times^N \mathcal{C}$ and let 
$\phi : \mathcal{X}\to Y\times H_n^{\Lambda,G}(Y)$ be the map 
$\phi ([\lambda,z]_{N})=[\pi(z)]_{N}$. Then 
\begin{equation}\label{e4.22}
\phi : \mathcal{X} \lto Y\times H_n^{\Lambda,G}(Y)
\end{equation}
is a smooth, proper family of $(\Lambda,G)$-covers of $Y$ branched in $n$ points. 
For every $(D,[m])\in H_n^{\Lambda,G}(Y)$ the fiber 
$\phi_{(D,[m])}:\mathcal{X}_{(D,[m])}\to Y$ has monodromy invariant 
$(D,[m])$. Every $(\Lambda,G)$-cover  of  $Y$  branched  in  $n$  points  is 
equivalent to a unique  fiber  of  the  family  \eqref{e4.22}  by  a  unique 
covering isomorphism.
\end{theorem}
%%%%%%%%%%%%%%%%
\begin{proof}
The composition of the finite, surjective morphisms 
$\Lambda \times \mathcal{C} \to Y\times H^G_n(Y) \to 
Y\times H_n^{\Lambda,G}(Y)$ given by 
$(\lambda,z)\mapsto \pi(z) \mapsto [\pi(z)]_{N}$ is $N$-invariant. Therefore \linebreak
$\mathcal{X}=(\Lambda \times \mathcal{C})/N$ has  a  structure  of  quotient 
algebraic variety and the map \linebreak
$\phi : \mathcal{X}\to Y\times H_n^{\Lambda,G}(Y)$ is a  finite,  surjective 
morphism. Let $\overline{N}=N/G$. By Lemma~\ref{4.20} one has that
\(
\mathcal{X} = (\Lambda \times\mathcal{C})/N \cong 
((\Lambda \times\mathcal{C})/G)/\overline{N} \cong
\tilde{\mathcal{X}}/\overline{N}
\)
and the cover $\psi:\tilde{\mathcal{X}}\to Y\times H^G_n(Y)$ is 
$\overline{N}$-equivariant. One  obtains  the  following 
commutative diagram of morphisms
\begin{equation}\label{e4.23}
\xymatrix{
\tilde{\mathcal{X}}\ar[r]^-{\kappa_2}\ar[d]_-{\psi}&\mathcal{X}
\ar[d]^-{\phi}\\
Y\times H^G_n(Y)\ar[r]^-{id\times q}&Y\times H^{\Lambda,G}_{n}(Y)
}
\end{equation}
where the horizontal ones are the quotient morphisms  with  respect  to  the 
actions of $\overline{N}$.
The action of $\overline{N}$ on 
$H^G_n(Y)$ is without fixed points since $Z_{S(\Lambda)}(G)=\{1\}$  (cf. Lemma~\ref{4.3}(iv)). Therefore  the 
same holds for the action of $\overline{N}$ on $\tilde{\mathcal{X}}$. Since 
$\tilde{\mathcal{X}}$ and the morphism 
$p_2\circ \psi :\tilde{\mathcal{X}}\to H^G_n(Y)$ are smooth 
(cf. Proposition~\ref{4.15}), the algebraic variety $\mathcal{X}$ and 
the morphism  $\pi_2\circ  \phi  :  \mathcal{X}\to  H_n^{\Lambda,G}(Y)$  are 
smooth as well. The morphism $\pi_2\circ  \phi $ is proper, since 
$\pi_{2}:Y\times H_n^{\Lambda,G}(Y)\to H_n^{\Lambda,G}(Y)$ is proper and 
$\phi$ is finite. For every $(D,[m])\in H_n^{\Lambda,G}(Y)$ the preimage 
by $\kappa_{2}$ of 
$\mathcal{X}_{(D,[m])}$ in $\tilde{\mathcal{X}}$ equals the  disjoint  union 
of 
$\tilde{\mathcal{X}}_{(D,
\overline{\sigma}\underline{m}\overline{\sigma}^{-1})}$, 
$\overline{\sigma}\in N/G$. Therefore by Proposition~\ref{4.15} the 
cover $\phi_{(D,[m])}:\mathcal{X}_{(D,[m])}\to Y$ is  a  $(\Lambda,G)$-cover 
of $Y$ branched in  $n$  points  with  monodromy  invariant  $(D,[m])$.  The 
properties of $\phi:\mathcal{X}\to Y\times H_n^{\Lambda,G}(Y)$ stated in the 
theorem are proved. The last statement follows from 
\cite[Proposition~2.19]{K8}
\end{proof}
%%%%%%%%%%
\section{Hurwitz moduli varieties parameterizing covers with a fixed monodromy group}\label{s4}
\begin{block}\label{2.22a}
We denote by $\Var_{\mathbb{C}}$ the category of algebraic varieties and by 
$(\Sets)$ the category of sets. 
Let $S$ be an  algebraic variety. We denote by 
$\mathcal{H}^{\Lambda,G}_{Y,n}(S)$ the set of
equivalence classes $[f:X\to Y\times S]$ of smooth, proper families of 
$(\Lambda,G)$-covers of $Y$ branched in $n$ points, parameterized by $S$
 (cf. Definition~\ref{2.15}).
Let $f:X\to Y\times S$ be a family of this type. Let $u: T\to S$ be a morphism of algebraic varieties. 
The pullback $X_{T}=X\times_{S}T\to T$    of  $\pi_{2}\circ  f:X\to  S$ is a smooth, proper morphism, $T$ is 
reduced, so the scheme $X_{T}$ is reduced as well 
(cf. \cite[p.184]{Ma2}),
and is isomorphic to the closed subvariety of 
$X\times T$, whose set of points is the set-theoretical fiber product 
$X_T=\{(x,t)|\pi_2\circ f(x)=u(t)\}$. The morphism 
$f_{T}:X_{T}\to Y\times T$ defined by $f_{T}(x,t)= 
(\pi_{1}\circ f(x),t)$ is 
a smooth, proper family of $(\Lambda,G)$-covers of $Y$ branched in 
$n$ points (cf. \cite[\S~3.8]{K8}) called the pullback of  $f:X\to Y\times S$.
The  pullbacks  of  equivalent  families   are 
equivalent. This defines a moduli functor 
$\mathcal{H}^{\Lambda,G}_{Y,n}: \Var_{\mathbb{C}}\to (\Sets)$. 
\end{block}
\begin{block}\label{4.44}
We need some results contained in \cite{K8}. Let $y_0\in Y$. 
Let $(p:\mathcal{C}(y_0)\to  \linebreak
Y\times  H^G_n(Y,y_0),\zeta)$ be the universal
family of pointed $G$-covers of $(Y,y_0)$ branched in $n$ points (cf. \S~\ref{4.14}).
Let $\mathcal{X}(y_0) = \Lambda \times^{G}\mathcal{C}(y_0)$ and let 
$\varphi : \mathcal{X}(y_0)\to Y\times H^G_n(Y,y_0)$ be the smooth, 
proper family of $(\Lambda,G)$-covers of $Y$ obtained from $p$ as in 
Proposition~\ref{3.45}. For  $\forall (D,m)\in H^G_n(Y,y_0)$ the monodromy 
invariant of 
$\varphi_{(D,m)}:\mathcal{X}(y_0)_{(D,m)}\to Y$ equals $(D,[m])$. Let 
$\lambda_{0}\in \Lambda$.
Let $N(\lambda_0)=\{\sigma  \in  N_{S(\Lambda)}(G)|\lambda_0\sigma=\lambda_0\}$. 
The group $N(\lambda_0)$ acts on $H^G_n(Y,y_0)$ by 
$\sigma\ast (D,m)=(D,\sigma m \sigma^{-1})$ (cf. \S~\ref{4.1aa}). This 
action is free. Let 
$H^{\Lambda,G}_{n,\lambda_0}(Y,y_0)=H^G_n(Y,y_0)/N(\lambda_0)$    be     the 
quotient algebraic variety. The set  of  points  of  this  smooth  algberaic 
variety 
\[
H^{\Lambda,G}_{n,\lambda_0}(Y,y_0) = \{(D,m^{N(\lambda_0)})|D\in (Y\setminus y_0)^{(n)}_{\ast}, 
m:\pi_1(Y\setminus D,y_0)\tto G\} 
\]
correspond bijectively to the set of 
equivalence classes of the pointed $(\Lambda,G)$-covers of $(Y,y_0)$ 
branched in $n$ points (cf. \cite{K8}). An action of the group $N(\lambda_0)$
on $\mathcal{X}(y_0)$ was constructed in \cite[Proposition~4.11]{K8}. 
It is an action by 
covering automorphisms of the composed cover 
$\mathcal{X}(y_0)\overset{\varphi}{\lto}Y\times H^G_n(Y,y_0)
\lto   Y\times   (Y\setminus    y_0)^{(n)}_{\ast}$    and    $\varphi$    is 
$N(\lambda_0)$-equivariant with respect to the action of $N(\lambda_0)$ on 
$Y\times H^G_n(Y,y_0)$ defined by 
$\sigma\ast (y,(D,m))=(y,(D,\sigma m \sigma^{-1}))$.
\par
Let $\mathcal{X}(y_0,\lambda_0)$ be the 
quotient algebraic variety:
$\mathcal{X}(y_0,\lambda_0)=\mathcal{X}(y_0)/N(\lambda_0)$. The 
$N(\lambda_0)$-equivariant cover 
$\varphi:\mathcal{X}(y_0)\to Y\times H^G_n(Y,y_0)$ descends to a cover \linebreak
$\phi_{1}:\mathcal{X}(y_0,\lambda_0)\to 
Y\times H^{\Lambda,G}_{n,\lambda_0}(Y,y_0)$. The morphism 
$\eta:H^G_n(Y,y_0)\to \mathcal{X}(y_0)$ defined by 
$\eta(D,m)=\pi(\lambda_0,\zeta(D,m))$ descends to a morphism 
$\xi:H^{\Lambda,G}_{n,\lambda_0}(Y,y_0)\to 
\mathcal{X}(y_0,\lambda_0)$ such that 
$\phi_{1}(\xi(D,m^{N(\lambda_0)}))=(y_{0},(D,m^{N(\lambda_0)}))$. The pair 
\begin{equation}\label{e4.46}
(\phi_{1}:\mathcal{X}(y_0,\lambda_0)\to 
Y\times H^{\Lambda,G}_{n,\lambda_0}(Y,y_0),\; \xi:H^{\Lambda,G}_{n,\lambda_0}(Y,y_0)\to 
\mathcal{X}(y_0,\lambda_0))
\end{equation}
 is a universal family 
for the smooth, proper families of pointed $(\Lambda,G)$-covers of $(Y,y_0)$ 
branched in $n$ points parameterized by algebraic varieties 
(cf. Definition~\ref{2.15} and \cite[Theorem~4.17]{K8}).
\end{block}
%%%%%%%%%%
\begin{proposition}\label{4.8}
Let $f:X\to Y\times S$ be a smooth family of $(\Lambda,G)$-covers of $Y$ 
branched in $n$ points. Let $B\subset Y\times S$ be the branch locus of 
$f$. Let $v:S\to H_n^{\Lambda,G}(Y)$ be the map 
$v(s)=(B_{s},[m]_{f_{s}})$, where $(B_{s},[m]_{f_{s}})$ is the 
monodromy invariant of $f_s:X_s\to Y$ 
(cf. \S~\ref{4.1}). Then $v$ is a morphism. 
\end{proposition}
\begin{proof}
The map $\beta:S\to Y^{(n)}_{\ast}$ given 
by $\beta(s)=B_{s}$ is a morphism by \cite[Proposition~2.6]{K7}.
One has $H_n^{\Lambda,G}(Y)=\cup_{y\in Y}U_1(y)$, every $U_1(y)$ is a 
Zariski open subset and 
$v^{-1}(U_1(y))=\beta^{-1}((Y\setminus y)^{(n)}_{\ast})$ is a Zariski 
open subset of $S$ for every $y\in Y$. Proving that $v$ is a morphism is 
a local matter so, without loss of generality, we may suppose that there is 
a point $y_{0}\in Y$ such that $f_s:X_s\to Y$ is unbranched at $y_{0}$ for 
$\forall s\in S$. Hence $v$ maps $S$ into $U_1(y_0)$. 
The map 
$v$ fits in the following commutative diagram
\[
\xymatrix{
 &   U_1(y_0)\ar[d]^-{\delta_{2}}\\
S\ar[ru]^-v\ar[r]_-{\beta}&  (Y\setminus y_0)^{(n)}_{\ast}
}
\]
where $\delta_{2}$ is the \'{e}tale cover defined by 
$\delta_{2}(D,[m])=D$ (cf. Proposition~\ref{4.5}(ii)). In 
order to prove that $v$ is a morphism it suffices to verify that $v$ is
continuous with respect to the topologies of $S^{an}$ 
and $U_1(y_0)^{an}$ 
 (cf. \cite[Corollary~4.5]{K7}), i.e. we have to show that for every 
$s\in S$ and every neighborhood $W$ of $v(s)$ the point $s$ is internal 
of $v^{-1}(W)$. Let $s_{0}$ be an arbitrary point of $S$. Let 
$\beta(s_{0})=D=\{b_1,\ldots,b_n\}$. 
Let ($\varepsilon :\Lambda \to f_{s_{0}}^{-1}(y_0)$,
$m:\pi_1(Y\setminus D,y_0)\tto G$) be a pair as in Definition~\ref{2.12a}
associated with $f_{s_0}:X_{s_0}\to Y$. Let us identify $U_1(y_0)$ with 
$H^G_n(Y,y_0)/N$ (cf. Proposition~\ref{4.5}(iii)). Then $v(s_{0})= (D,m^{N})$.
Let $N_{(D,m^{N})}(U_1,\ldots,U_n)$ be any of the open sets of 
the basis of neighborhoods of $v(s_0)$ in $U_1(y_0)^{an}$ 
contained in $W$ (cf. \S~\ref{4.7}).
It was shown, in the course of the proof of Lemma~3.5 of \cite{K8}, that 
there exists a connected neighborhood $V\subset |S^{an}|$ of $s_0$, 
such that $\beta(V)\subset N_D(U_1,\ldots,U_n)$ and for every $s\in V$ 
there exists a bijection $\varepsilon_s :\Lambda \to f^{-1}_s(y_0)$ such
that the epimorphism $m_s = m(\beta(s))$ (cf. \S~\ref{2.16}) coupled with 
$\varepsilon_s$ satisfies the conditions of Definition~\ref{2.12a} for 
$f_s:X_s\to Y$. Therefore $v(s) = (\beta(s), m(\beta(s))^N))$ belongs to 
$N_{(D,m^{N})}(U_1,\ldots,U_n)$. This shows that $v(V)\subset W$.
\end{proof}
%%%%%%%%%
The next proposition is a partial inverse of Proposition~\ref{4.8}.
\begin{proposition}\label{4.10}
Let $v:S\to H_n^{\Lambda,G}(Y)$ be a morphism.  For  every  $s\in  S$  there 
exists a Zariski open neighborhood $U$ of $s$, an \'{e}tale Galois cover 
$\mu :\tilde{U}\to U$ with Galois group isomorphic to 
$N_{S(\Lambda)}(G)/Z_{S(\Lambda)}(G)$ and a smooth, proper family of 
$(\Lambda,G)$-covers of $Y$ branched in $n$ points 
$f:X\to Y\times \tilde{U}$ such that $v|_{U}\circ \mu$ equals  the  morphism 
$\tilde{v}:\tilde{U}\to H_n^{\Lambda,G}(Y)$ associated with 
$f:X\to Y\times \tilde{U}$.
\end{proposition}
\begin{proof}
Let $v(s)\in U_1(y_{0})$ for some $y_0\in  Y$.  Let  $U=v^{-1}(U_1(y_{0}))$. 
Let \linebreak
$\nu_{1}: H^G_n(Y,y_0)\to U_1(y_{0})$  be  the  \'{e}tale  Galois  cover 
given by $\nu_{1}(D,m)=(D,[m])$ (cf. Proposition~\ref{4.5}(iii)). Let 
$\tilde{U}=U\times_{U_1(y_{0})}H^G_n(Y,y_0)$. One has a Cartesian diagram
\[
\xymatrix{
\tilde{U}\ar[r]^-{u}\ar[d]_-{\mu}&H^G_n(Y,y_0)\ar[d]^-{\nu_1}\\
U\ar[r]^-{v|_U}&U_1(y_0)
}
\]
where $\mu:\tilde{U}\to U$ is an \'{e}tale Galois cover  with  Galois  group 
isomorphic to $N_{S(\Lambda)}(G)/Z_{S(\Lambda)}(G)$ \cite[Proposition~A7.1.3]{KM}. 
Let $\varphi :\mathcal{X}(y_0)\to Y\times H^G_n(Y,y_0)$ be the smooth, proper family
of $(\Lambda,G)$-covers of $Y$ branched in $n$ points defined in \S~\ref{4.44}.
Let $f:X\to Y\times \tilde{U}$ be the pullback of $\varphi$ by 
$u:\tilde{U}\to H^G_n(Y,y_0)$ (cf. \cite[\S~3.8]{K8}). The morphism 
$\tilde{v}: \tilde{U}\to H_n^{\Lambda,G}(Y)$ associated with 
$f:X\to Y\times \tilde{U}$ equals $\nu_{1}\circ u$. Therefore 
$v|_{U}\circ \mu = \tilde{v}$.
\end{proof}
%%%%%%%%
Our next goal is to prove that, provided $Z_{S(\Lambda)}(G)=\{1\}$, the family 
$\phi : \mathcal{X} \lto Y\times H_n^{\Lambda,G}(Y)$ of Theorem~\ref{4.22} is universal for 
the smooth, proper families of ($\Lambda,G$)-covers branched in $n$ points parameterized 
by algberaic varieties.
%%%%%%%%
\begin{lemma}\label{4.25}
Let $Z_{S(\Lambda)}(G)=\{1\}$. Let $y_0\in Y$. Consider the family \eqref{e4.46} 
of $(\Lambda,G$)-covers of $Y$, 
$\phi_{1}:\mathcal{X}(y_0,\lambda_0)\to 
Y\times H^{\Lambda,G}_{n,\lambda_0}(Y,y_0)$. Let 
$\rho:H^{\Lambda,G}_{n,\lambda_0}(Y,y_0)\to H_n^{\Lambda,G}(Y)$ be the 
map defined by $\rho(D,m^{N(\lambda_0)})=(D,[m])$. Consider the 
commutative diagram of maps
\begin{equation}\label{e4.25}
\xymatrix{
\mathcal{X}(y_{0},\lambda_0)\ar[r]^-{q}\ar[d]_-{\phi_1}&\mathcal{X}
\ar[d]^-{\phi}\\
Y\times H^{\Lambda,G}_{n,\lambda_0}(Y,y_0)\ar[r]^-{id\times \rho}&Y\times 
H^{\Lambda,G}_{n}(Y)
}
\end{equation}
where $q$ is the map whose restriction on 
$\mathcal{X}(y_0,\lambda_0)_{(D,m^{N(\lambda_0)})}$ is the unique 
covering isomorphism to $\mathcal{X}_{(D,[m])}$. Then $\rho$ and $q$ are 
morphisms.
\end{lemma}
\begin{proof}
One has $N(\lambda_0)\subset N_{S(\Lambda)}(G) = N$ and the map 
$\rho$ equals the composition of morphisms (cf. \cite[Proposition~4.8]{K8} and 
Proposition~\ref{4.5}(iii))
\[
H^{\Lambda,G}_{n,\lambda_0}(Y,y_0) = H^G_n(Y,y_0)/N(\lambda_0) \to
H^G_n(Y,y_0)/N \cong U_1(y_{0}) \eto H_n^{\Lambda,G}(Y).
\]
Therefore $\rho$ is a morphism.
\par
In order to prove that $q$ is a morphism we consider first a diagram analogous to 
\eqref{e4.25} in which the left vertical morphism is replaced by 
$\varphi :\mathcal{X}(y_0)\to Y\times H^G_n(Y,y_0)$. 
Consider the left action of $G$ on $\Lambda \times \mathcal{C}(y_0)$ defined 
by $h\ast (\lambda,z)=(\lambda,h\ast z)$ (cf. \S~\ref{4.14}). It commutes with 
the action of $G$ on $\Lambda \times \mathcal{C}(y_0)$ defined by 
$g(\lambda,z)=(\lambda g^{-1},gz)$. So, an action of $G\times G$ on 
$\Lambda \times \mathcal{C}(y_0)$ is defined by 
$(g,h)(\lambda,z)=(\lambda g^{-1},g(h\ast z))=
(\lambda g^{-1},h\ast (gz))$. Let 
$\tilde{\mathcal{X}}[y_{0}] = \psi^{-1}(Y\times U(y_0))
\cong \Lambda \times^{G}\mathcal{C}[y_0]$ (cf. Proposition~\ref{4.15}). 
The morphism 
$\kappa :\mathcal{C}(y_0)\to \mathcal{C}[y_0]$ (cf. \S~\ref{4.14}) is $G$-invariant with respect to the 
$\ast$-action and induces an isomorphism of $\mathcal{C}(y_0)/G$ with $\mathcal{C}[y_0]$. 
 It induces a morphism 
$\kappa_{1}:\mathcal{X}(y_0) = \Lambda \times^{G}\mathcal{C}(y_0)
\to \Lambda \times^{G}\mathcal{C}[y_0] = \tilde{\mathcal{X}}[y_0]$, which 
fits in the following commutative diagram of morphisms 
\begin{equation}\label{e4.17a}
\xymatrix{
\Lambda \times \mathcal{C}(y_0)\ar[r]^-{id \times \kappa}\ar[d]&\Lambda \times \mathcal{C}[y_0]\ar[d]\\
\Lambda \times^G \mathcal{C}(y_0)\ar[r]^-{\kappa_1}&\Lambda \times^G \mathcal{C}[y_0]
}
\end{equation}
where the vertical morphisms are the quotient morphisms with respect to  the 
action $g(\lambda,z)=(\lambda g^{-1},gz)$. Therefore 
$\Lambda \times^{G}\mathcal{C}[y_0] \cong 
\Lambda \times \mathcal{C}(y_0)/G\times G$,
$\kappa_{1}:\mathcal{X}(y_0)\to \tilde{\mathcal{X}}[y_{0}]$ 
is invariant with respect to the $\ast$-action
of $G$ on $\mathcal{X}(y_0)$ and induces an isomorphisms $\mathcal{X}(y_0)/G \cong \tilde{\mathcal{X}}[y_{0}]$.
Moreover, using \eqref{e4.16},  $\kappa_{1}$ fits in the following 
commutative diagram of morphisms
\begin{equation}\label{e4.17}
\xymatrix{
\mathcal{X}(y_0)\ar[r]^-{\kappa_1}\ar[d]_-{\varphi}&\tilde{\mathcal{X}}[y_0]
\ar[d]^-{\psi|_{\tilde{\mathcal{X}}[y_0]}}\\
Y\times H^G_n(Y,y_0)\ar[r]^-{id\times \nu}&Y\times U(y_0)
}
\end{equation}
where $\varphi$ is equivariant with respect to the $\ast$-actions of $G$.
Consider the following commutative diagram of morphisms
\begin{equation}\label{e4.25a}
\xymatrix{
\mathcal{X}(y_0)\ar[r]^-{\kappa_1}\ar[d]_-{\varphi}&\tilde{\mathcal{X}}[y_0]\ar[d]
\ar@{^{(}->}[r]&\tilde{\mathcal{X}}\ar[d]^-{\psi}\ar[r]&\mathcal{X}\ar[d]^-{\phi}\\
Y\times H^G_n(Y,y_0)\ar[r]^-{id\times \nu}&Y\times U(y_0)\ar@{^{(}->}[r]&Y\times H^G_n(Y)\ar[r]
&Y\times H^{\Lambda,G}_{n}(Y).
}
\end{equation}
where the first square is \eqref{e4.17} and the third one is  \eqref{e4.23}. 
The composition of the bottom morphisms equals $id_{Y}\times \nu_{1}$, where 
$\nu_{1}$ is given by $\nu_{1}(D,m)=(D,[m])$. Let 
$\tilde{q}:\mathcal{X}(y_0)\to \mathcal{X}$ be the composition  of  the  top 
morphisms. The morphism $\varphi$ is $N(\lambda_0)$-equivariant 
(cf. \S~\ref{4.44}). We claim that both morphisms 
$id_{Y}\times \nu_{1}$ and $\tilde{q}$ are $N(\lambda_0)$-invariant. This is 
clear for $id_{Y}\times \nu_{1}$. Let $(D,m)\in H^G_n(Y,y_0)$.
Both the $\ast$-action of $G$ on $H^G_n(Y,y_0)$ and the action of 
$\overline{N}=N/G$ on $H^G_n(Y)$ are free, $\varphi$ is $G$-equivariant 
and $\psi$ is $\overline{N}$-equivariant, so  the restriction of $\tilde{q}$ 
on $\mathcal{X}(y_0)_{(D,m)}$ is a covering isomorphism 
with $\mathcal{X}_{(D,[m])}$. Let $\sigma \in N(\lambda_0)$ and
let $T_{\sigma}:\mathcal{X}(y_0)\to \mathcal{X}(y_0)$ be the 
morphism $z\mapsto \sigma z$ (cf. \S~\ref{4.44}). 
The morphism $\varphi$ is $N(\lambda_0)$-equivariant, so
the restriction of $T_{\sigma}$ on $\mathcal{X}(y_0)_{(D,m)}$ is 
a covering isomorphism with $\mathcal{X}(y_0)_{(D,\sigma m \sigma^{-1})}$.
Therefore the restrictions of $\tilde{q}$ and $\tilde{q}\circ T_{\sigma}$ on 
$\mathcal{X}(y_0)_{(D,m)}$ are equal, since $Z_{S(\Lambda)}(G)=\{1\}$ by hypothesis.
This shows that $\tilde{q}$ is $N(\lambda_0)$-invariant.
\par
By definition 
$\mathcal{X}(y_0,\lambda_0)=\mathcal{X}(y_0)/N(\lambda_0)$, so 
$\tilde{q}$ can be decomposed through the quotient morphism 
$\mathcal{X}(y_0)\lto \mathcal{X}(y_0,\lambda_0)
\overset{q_1}{\lto}\mathcal{X}$, where $q_{1}$ is a morphism.
%%%%%
The action of $N(\lambda_0)$ on $H^G_n(Y,y_0)$ is free and 
$\varphi$ is $N(\lambda_0)$-equivariant, so
$\mathcal{X}(y_0)_{(D,m)}\to 
\mathcal{X}(y_0,\lambda_0)_{(D,m^{N(\lambda_0)})}$ is a 
covering isomorphism. This shows by the above that
the restriction of $q_{1}$ on 
$\mathcal{X}(y_0,\lambda_0)_{(D,m^{N(\lambda_0)})}$ is a covering 
isomorphism with $\mathcal{X}_{(D,[m])}$. By the uniqueness of such 
covering isomorphisms, due to the condition $Z_{S(\Lambda)}(G)=\{1\}$, 
one obtains that $q=q_{1}$. Therefore $q$ is a morphism.
\end{proof}
%%%%%%%%%%
\begin{lemma}\label{4.27}
Let $X, \tilde{X}$ and $Z$ be algebraic varieties. Let 
\[
\xymatrix{
\tilde{X}\ar[d]_-{\pi}\ar[dr]^-{\tilde{\varphi}}&\\
X\ar[r]^-{\varphi}&Z
}
\]
be a commutative diagram of  maps,  where  $\pi$  is  a  finite,  \'{e}tale, 
surjective morphism and $\tilde{\varphi}$ is a morphism. Then 
$\varphi :X\to Z$ is a morphism.
\end{lemma}
\begin{proof}
The holomorphic map $\pi^{an}:\tilde{X}^{an}\to X^{an}$  is  unramified  and 
flat by \linebreak
\cite[Proposition~3.1]{SGA1}, hence it is locally biholomorphic 
by \cite[Th\'{e}or\`{e}me~3.1]{Gr1}. The equality 
$\tilde{\varphi}^{an}=\varphi \circ \pi^{an}$ implies that the map 
$\varphi : X^{an}\to Z^{an}$ is holomorphic. Let 
$\Gamma_{\varphi}\subset X\times Z$ and 
$\Gamma_{\tilde{\varphi}}\subset \tilde{X}\times Z$ be the graphs of 
$\varphi$ and $\tilde{\varphi}$ respectively. The morphism 
$\pi \times id_{Z}:\tilde{X}\times Z\to X\times Z$ is finite and surjective, 
$\Gamma_{\tilde{\varphi}}$ is Zariski closed in $\tilde{X}\times Z$ and 
$\Gamma_{\varphi}=\pi \times id_{Z}(\Gamma_{\tilde{\varphi}})$. Therefore 
$\Gamma_{\varphi}$ is Zariski closed in $X\times Z$. By 
\cite[Proposition~8]{Se3} $\varphi:X\to Z$ is a morphism.
\end{proof}
%%%%%%%%
In the next theorem we assume the setup of \S~\ref{2.0}.
\begin{theorem}\label{4.28}
Suppose that $Z_{S(\Lambda)}(G)=\{1\}$. The algebraic variety 
$H_n^{\Lambda,G}(Y)$ is a fine moduli variety for the moduli functor 
$\mathcal{H}^{\Lambda,G}_{Y,n}$ of smooth, proper families of 
$(\Lambda,G)$-covers of $Y$ branched in $n$ points (cf. \S~\ref{2.22a}). 
The universal family is 
\begin{equation}\label{e4.28}
\phi : \mathcal{X} \lto Y\times H_n^{\Lambda,G}(Y)
\end{equation}
(cf. Theorem~\ref{4.22}).
\end{theorem}
%%%%%%%%
\begin{proof}
Let $[f:X\to Y\times S]\in \mathcal{H}^{\Lambda,G}_{Y,n}(S)$. Let 
$B\subset Y\times S$ be the branch locus of $f$ and let 
$v:S\to H_n^{\Lambda,G}(Y)$, where 
$v(s)=(B_{s},[m]_{f_{s}})$, be the  morphism  of  Proposition~\ref{4.8}.  We 
want to prove that $f:X\to Y\times S$ is equivalent to the pullback by $v$ of the 
family \eqref{e4.28} (cf. \S~\ref{2.22a}). This is  the  unique  morphism  with 
this property since the monodromy invariant classifies the 
$(\Lambda,G)$-covers of $Y$ up to equivalence. For every $s\in S$ there 
exists a unique isomorphism $g_{s}:X_{s}\to \mathcal{X}_{v(s)}$ such that 
$\phi_{v(s)}\circ g_{s}=(id_{Y}\times v)\circ f_{s}$ (cf. Theorem~\ref{4.22}). 
Let $g:X\to \mathcal{X}$ be the map whose restriction on every fiber 
$\mathcal{X}_{s}$ equals $g_{s}$. One obtains the following commutative 
diagram of maps
\begin{equation}\label{e4.29}
\xymatrix{
X\ar[r]^-{g}\ar[d]_-{f}&\mathcal{X}\ar[d]^-{\phi}\\
Y\times S\ar[r]^-{id\times v}&Y\times H^{\Lambda,G}_{n}(Y)
}
\end{equation}
We claim that $g$ is a morphism and  \eqref{e4.29}  is  a  Cartesian 
diagram. One has an open affine covering 
$H_n^{\Lambda,G}(Y)=\cup_{y\in Y}U_{1}(y)$ (cf. Proposition~\ref{4.5}) and 
$g^{-1}(\phi^{-1}(Y\times U_1(y)))= 
f^{-1}((id_{Y}\times v)^{-1}(Y\times U_1(y)))$ is a Zariski open subset 
of $X$ for every $y\in Y$. In order to prove that $g$ is a morphism
it suffices to prove that its restriction on each of these  open  subsets  
is  a  morphism,  so  without  loss  of 
generality, we may suppose that there exists a point $y_0\in Y$ such that 
$f_s:X_s\to Y$ is unramified at $y_{0}$ for every $s\in S$. One has 
$\{y_{0}\}\times S\subset Y\times S\setminus B$. Let 
$T=f^{-1}(\{y_{0}\}\times S)$. The composition 
$\mu : T\to \{y_{0}\}\times S\overset{\sim}{\lto} S$ is finite, 
\'{e}tale and surjective (cf. \cite[Proposition~2.6(iii)]{K7}). Let 
$f_{T}:X_{T}\to Y\times T$ be the pullback family. The morphism 
$\theta : T\to X_{T}=X\times_{S} T$ defined by $\theta(t)=(t,t)$ satisfies 
$f_{T}(\theta(t))=(y_{0},t)$ 
for $\forall t\in T$, so $(f_{T}:X_{T}\to Y\times T,\theta)$  is  a  smooth, 
proper family of pointed $(\Lambda,G)$-covers of $(Y,y_0)$ 
branched in $n$ points. By the universality of \eqref{e4.46}
\cite[Theorem~4.17]{K8} and Lemma~\ref{4.25} one 
has the following commutative diagram of morphisms
\begin{equation*}
\xymatrix{
X_T\ar[r]^-{h}\ar[d]_-{f_T}&\mathcal{X}(y_0,\lambda_0)\ar[d]^-{\phi_1}\ar[r]^-{q}
&\mathcal{X}\ar[d]^-{\phi}\\
Y\times T\ar[r]^-{id\times u}&Y\times H^{\Lambda,G}_{n,\lambda_0}(Y,y_0)\ar[r]^-{id\times \rho}
&Y\times H^{\Lambda,G}_{n}(Y)
}
\end{equation*}
where the left square is Cartesian. Since $X\times_{S}T\cong T\times_{S}X$,
the variety $X_{T}$ is isomorphic  to  the  pullback  of  $T\to  S$  by  the 
morphism $X\to S$. Therefore $\pi :X_{T}\to X$ defined by 
$\pi(x,t)=x$ is a finite, \'{e}tale, surjective morphism. Let 
$\tilde{g}=q\circ h:X_{T}\to \mathcal{X}$. The diagram of maps 
\begin{equation*}
\xymatrix{
X_T\ar[d]_-{\pi}\ar[dr]^-{\tilde{g}}&\\
X\ar[r]^-{g}&\mathcal{X}
}
\end{equation*}
is commutative. In fact, let $t\in T$ and let $s=\mu(t)$. The restriction
of $g\circ \pi$ on $(X_{T})_{t}$ equals the composition of the covering 
isomorphisms over $Y$, $\pi_{t}:(X_{T})_{t}\to X_{s}$ and 
$g_{s}:X_{s}\to \mathcal{X}_{v(s)}$. The restriction of $\tilde{g}$ on 
$(X_{T})_{t}$ equals the composition of the covering 
isomorphisms over $Y$, 
$h_{t}:(X_{T})_{t}\to \mathcal{X}(y_0,\lambda_0)_{u(t)}$ and 
$q_{u(t)}:\mathcal{X}(y_0,\lambda_0)_{u(t)}\to \mathcal{X}_{\rho(u(t))}$. 
One has $v(\mu(t))=(B_{s},[m]_{f_{s}})=\rho(u(t))$. By the uniqueness of 
the covering isomorphisms of  $(\Lambda,G)$-covers  of  $Y$  with  the  same 
monodromy invariant, due  to  the  condition  $Z_{S(\Lambda)}(G)=\{1\}$,  we 
conclude  that  $\tilde{g}_{t}=(g\circ  \pi)_{t}$  for  $\forall  t\in   T$. 
Therefore $\tilde{g}=g\circ \pi$. Applying Lemma~\ref{4.27} one obtains that 
$g$ is a morphism as claimed.
\par
Let $g_{S}:X\to \mathcal{X}_{S}=S\times_{H_n^{\Lambda,G}(Y)}\mathcal{X}$  be 
the induced morphism. This is an $S$-morphism and for every $s\in S$ the 
induced morphisms on the scheme-theoretical fibers 
$(g_{S})_{s}:X_{s}\to (\mathcal{X}_{S})_{s}$ is a covering isomorphism  over 
$Y$ by the construction of $g:X\to \mathcal{X}$. Therefore by 
\cite[Proposition~4.6.7]{EGAIII}   $g_{S}:X\to    \mathcal{X}_{S}$    is    an 
isomorphisms (cf. \cite[Lemma~4.16]{K8}). 
We conclude that \eqref{e4.29} is a Cartesian diagram, so the family 
$f:X\to Y\times S$ is equivalent to the pullback of the family 
$\phi:\mathcal{X}\to Y\times H_n^{\Lambda,G}(Y)$ by the morphism 
$v:S\to H_n^{\Lambda,G}(Y)$.
\end{proof}
\begin{block}\label{4.32}
Let $M$ be an algebraic variety. For every algebraic variety $S$  denote  by 
$\Hom_{\mathbb{C}}(S,M)$ the set of morphisms from $S$ to $M$. Let us  denote 
by $\Spec \mathbb{C}$ the algebraic variety with one point. Then 
$\Hom_{\mathbb{C}}(\Spec \mathbb{C},M)=M(\mathbb{C})$ is a set bijective  to 
$M$. The mapping $h_{M}(S)=\Hom(S,M)$ defines a contravariant functor 
$h_{M}:\Var_{\mathbb{C}}\to (\Sets)$ from the category of algebraic varieties 
to the category of sets. 
\end{block}
In the next theorem we assume the setup of \S~\ref{2.0} and use the definition 
of coarse moduli variety of 
\cite[Definition~5.6]{M2} adapted to the category of  algebraic  varieties
\begin{theorem}\label{4.32a}
The mapping which with every 
$[X\to Y\times S]\in \mathcal{H}^{\Lambda,G}_{Y,n}(S)$ associates the 
morphism  $v(S):S\to  H_n^{\Lambda,G}(Y)$  of  Proposition~\ref{4.8}  is a 
well-defined natural transformation of contravariant functors 
$\phi:\mathcal{H}^{\Lambda,G}_{Y,n}\to h_{H_n^{\Lambda,G}(Y)}$. 
The couple $(H_n^{\Lambda,G}(Y),\phi)$ is a coarse moduli variety of 
the moduli functor $\mathcal{H}^{\Lambda,G}_{Y,n}$. 
\end{theorem}
\begin{proof}
If $f:X\to Y\times S$ is equivalent to $f_{1}:X_{1}\to Y\times S$, then 
for every $s\in S$ the $(\Lambda,G)$-covers $f_s:X_s\to Y$ and 
$f_{1s}:X_{1s}\to Y$ have the  same monodromy  invariant.  so  both  families 
define the same morphism $v(S):S\to H_n^{\Lambda,G}(Y)$. If  $u:T\to  S$  is 
a morphism and $f_{T}:X_{T}\to Y\times T$ is the pullback family of 
$f:X\to Y\times S$ then for every $t\in T$ the $(\Lambda,G)$-cover 
$(f_{T})_t:(X_{T})_t\to Y$ is equivalent to $f_{u(t)}:X_{u(t)}\to Y$, 
therefore $v(T)=v(S)\circ u$. This shows that the collection of 
mappings 
\[
\phi(S) : \mathcal{H}^{\Lambda,G}_{Y,n}(S) \to 
\Hom_{\mathbb{C}}(S,H_n^{\Lambda,G}(Y))
\]
is a well-defined natural transformation 
$\phi:\mathcal{H}^{\Lambda,G}_{Y,n} \to h_{H_n^{\Lambda,G}(Y)}$.
\par
Let $S=\Spec \mathbb{C}$. Then 
$\mathcal{H}^{\Lambda,G}_{Y,n}(\Spec \mathbb{C})$ is the set of  equivalenve 
classes of $(\Lambda,G)$-covers of $Y$ branched in $n$ points and 
$\phi(\Spec \mathbb{C})$ transforms every $[f:X\to Y]$ in its 
monodromy invariant $(D,[m]_{f})$. Hence 
\(
\phi(\Spec \mathbb{C}):
\mathcal{H}^{\Lambda,G}_{Y,n}(\Spec \mathbb{C})\to H_n^{\Lambda,G}(Y)
\)
is a bijection by \cite[Proposition~2.19]{K8}. This is Condition~(i) of 
\cite[Definition~5.6]{M2}.
\par
Let us verify Condition~(ii). Suppose there is an algebraic 
variety $M$ and a natural transformation 
$\psi:\mathcal{H}^{\Lambda,G}_{Y,n}\to h_{M}$. By Yoneda's lemma we have  to 
prove that there exists a unique morphism $g:H_n^{\Lambda,G}(Y)\to  M$  such 
that for every algebraic variety $S$ and every $[f:X\to Y\times S]\in \mathcal{H}^{\Lambda,G}_{Y,n}(S)$  the 
images $v(S):S\to H_n^{\Lambda,G}(Y)$ and $w(S):S\to M$, by 
$\phi(S)$ and  $\psi(S)$  respectively,  fit  in  the  following  commutative 
diagram
\begin{equation}\label{e4.34}
\xymatrix{
S\ar[r]^-{v(S)}\ar[dr]_-{w(S)}&H_n^{\Lambda,G}(Y)\ar[d]^-{g}\\
&M
}
\end{equation}
The uniqueness of $g$, if it exists, is clear, since for $S= \Spec  \mathbb{C}$,
$\phi(\Spec  \mathbb{C})$  is   bijective,   so   $\psi(\Spec   \mathbb{C})$ 
determines in a unique way the map of sets $g:H_n^{\Lambda,G}(Y)\to M$.  Let 
us prove the existence of $g$. Define the map of sets 
$g:H_n^{\Lambda,G}(Y)\to M$ as follows. For every 
$(D,[m])\in H_n^{\Lambda,G}(Y)$. Let $f:X\to Y$ be a $(\Lambda,G)$-cover  of 
$Y$ with monodromy invariant $(D,[m])$. Let 
$g((D,[m]))=\psi(\Spec \mathbb{C})([f:X\to Y])$. The  equality  of  maps  of 
sets $w(S)=g\circ v(S)$ holds, since by functoriality of $v(S)$  and  $w(S)$ 
with respect to base change, 
one has for $\forall s\in S$, 
$w(S)(s)=\psi(\Spec \mathbb{C})([f_s:X_s\to Y])$, 
$v(S)(s)=(B_{s},[m]_{f_{s}})$ and 
$g((B_{s},[m]_{f_{s}}))=\psi(\Spec  \mathbb{C})([f_s:X_s\to  Y])$   by   the 
definition of $g$. The variety $H_n^{\Lambda,G}(Y)$ is a union of the 
Zariski open subsets $U_1(y)$, $y\in Y$ (cf. \S~\ref{4.1aa} and
Proposition~\ref{4.5}). In order to prove that $g$ is a morphism it suffices 
to prove that $g|_{U_1(y_{0})}:U_1(y_{0})\to M$ is a morphism for every 
$y_0\in Y$. Let $S=H^G_n(Y,y_0)$ and let 
$\varphi :\mathcal{X}(y_0)\to Y\times H^G_n(Y,y_0)$ be the smooth, proper  
family of $(\Lambda,G)$-covers of $Y$ defined in \S~\ref{4.44}. Let 
$w(S):H^G_n(Y,y_0)\to M$ be the associated morphism. The morphism 
$w(S)$ is invariant with respect to the action of $N=N_{S(\Lambda)}(G)$ on 
$H^G_n(Y,y_0)$ defined by $\sigma \ast (D,m) = (D,\sigma m \sigma^{-1})$. In 
fact, for every $(D,m)\in H^G_n(Y,y_0)$ and every $\sigma \in N$ the 
$(\Lambda,G)$-covers $\mathcal{X}(y_0)_{(D,m)}\to Y$ and 
$\mathcal{X}(y_0)_{(D,\sigma m \sigma^{-1})}\to Y$
are equivalent since they have the same monodromy invariant 
$(D,[m])=(D,[\sigma m \sigma^{-1}])$. By Lemma~\ref{4.3}(ii) and 
Proposition~\ref{4.5}(iii) one has 
$U_1(y_{0})\cong H^G_n(Y,y_0)/N$, furtermore 
$w(S)((D,m))=g((D,[m]))$, therfore $g|_{U_1(y_{0})}$ is a  morphism  by  the 
universal property of quotient varieties.
\end{proof}
%%%%%%%%%%%%%%
\begin{block}\label{4.50}
Let $O_{1},\ldots,O_{k}$ be conjugacy classes of $G$, $O_{i}\neq  O_{j}$  if 
$i\ne j$. Let $\underline{O}_i \in \mathbb{C}[G]$ be the sum of the elements of $O_{i}$. 
Let $\underline{n}=n_1\underline{O}_1+\cdots+n_k \underline{O}_k$, where 
$n_{i}\in \mathbb{N}\setminus \{0\}$. Let  $|\underline{n}|=n_{1}+\cdots+n_{k}=n$.
Let $D\in Y^{(n)}_{\ast}$ and let $y\in Y\setminus D$. Let 
$\gamma_{i}, i=1,\ldots,n$, be closed paths based at $y$ as in 
\S~\ref{2.2}. Let $m:\pi_1(Y\setminus D,y)\to G$ be an epimorphism. 
Consider the condition 
\begin{equation}\label{e4.50}
n_{i}\quad \text{of the elements}\quad m([\gamma_{j}])\quad 
\text{belong to}\quad O_{i}\quad \text{for}\quad i=1,\ldots,k.
\end{equation}
This condition on $m$ is independent on the choice of the closed paths 
$\gamma_{i}, i=1,\ldots,n$ (cf. \S~\ref{2.2}). Let 
$y_{1}, y_{2}\in Y\setminus D$ and let $m_{1}:\pi_1(Y\setminus D,y_1)\to G$, 
$m_{2}:\pi_1(Y\setminus D,y_2)\to G$ be two epimorphisms. Let 
$m_{1}\sim_G m_{2}$ (cf. \S~\ref{4.1}). Then $m_{1}$ satisfies 
Condition~\eqref{e4.50} if and only if $m_{2}$ satisfies it. We say that 
a $G$-cover $p:C\to Y$  is of branching type $\underline{n}$ if 
its branch locus $D$ has cardinality $n=|\underline{n}|$ and
its monodromy invariant $(D,\underline{m}_{p})$ 
(cf. \S~\ref{4.1}) has the property that every epimorphism of 
$\underline{m}_{p}$ satisfies Condition~\eqref{e4.50}. The set of 
$(D,\underline{m})\in H^G_n(Y)$ of this type is denoted by 
$H^G_{\underline{n}}(Y)$. If $H^G_{\underline{n}}(Y)\neq \emptyset$, then it 
is a union of connected components in the Zariski topology of 
$H^G_n(Y)$ (cf. \cite{K7}).
\end{block}
%%%%%%%
\begin{definition}\label{4.51}
Let $\underline{n}=n_1\underline{O}_1+\cdots+n_k \underline{O}_k$ be as above. Let
$f:X\to Y$ be a $(\Lambda,G)$-cover of $Y$. 
We say that it is of branching  type  $\underline{n}$ if 
its branch locus $D$ has cardinality $n=|\underline{n}|$
and one of the following equivalent conditions is satisfied 
(cf. Proposition~\ref{4.39}).
\par
(i) There is a point $y\in Y\setminus D$ and a pair 
$\varepsilon:\Lambda \overset{\sim}{\lto}f^{-1}(y)$, 
$m:\pi_1(Y\setminus D,y)\to G$ as in Definition~\ref{2.12a}  such  that  $m$ 
satisfies Condition~\eqref{e4.50}. 
\par
(ii) There is a $G$-cover $p:C\to Y$ branched in $D$ of branching type 
$\underline{n}$, such that $f:X\to Y$ is equivalent to 
$\Lambda \times^{G}C\to Y$.
\end{definition}
%%%%%%%%%%%
\begin{block}\label{4.51a}
Notice that if $N_{S(\Lambda)}(G) = Z_{S(\Lambda)}(G)\cdot G$ the branching type is 
an invariant with respect to the 
equivalence of $(\Lambda,G)$-covers. More generally this is true if 
$\sigma O_i \sigma^{-1} = O_i$ for every $\sigma \in N_{S(\Lambda)}(G)$ and every
$i=1,\ldots,k$. If this condition holds, then the moduli functor of smooth, proper
families of $(\Lambda,G)$-covers of $Y$ of branching type $\underline{n}$ is well-defined:
$\mathcal{H}^{\Lambda,G}_{Y,\underline{n}}:\Var_{\mathbb{C}}\to (Sets)$ (cf. \S~\ref{3.1}).
Consider the \'{e}tale, Galois cover 
$q:H^G_n(Y)\to H_n^{\Lambda,G}(Y)$ defined by 
$q((D,\underline{m}))=(D,[m])$ (cf. Proposition~\ref{4.5}(i)). 
Let $\underline{n}= n_1\underline{O}_1+\cdots  +n_k\underline{O}_k$.
For every $\sigma \in N_{S(\Lambda)}(G)$ one has 
$\sigma \ast H^G_{\underline{n}}(Y) = H^G_{\underline{n}'}(Y)$, 
where $\underline{n}' = n_1\underline{O'}_1+\cdots +n_k\underline{O'}_k$, $O'_{i}=\sigma O_{i}\sigma^{-1}$.
Provided $H^G_{\underline{n}}(Y)\neq \emptyset$ we denote 
the image $q(H^G_{\underline{n}}(Y))$ by 
$H_{\underline{n}}^{\Lambda,G}(Y)$. It is a union of connected components 
in the Zariski topology of $H_n^{\Lambda,G}(Y)$. If
$Z_{S(\Lambda)}(G)=\{1\}$, we denote by 
$\phi_{\underline{n}}:\mathcal{X}_{\underline{n}}\to 
Y\times H_{\underline{n}}^{\Lambda,G}(Y)$ the restriction of the family 
$\phi:\mathcal{X}\to Y\times H_n^{\Lambda,G}(Y)$ 
(cf. Theorem~\ref{4.22}). 
\end{block}
%%%%%%
\begin{theorem}\label{4.52}
Suppose that $Z_{S(\Lambda)}(G)=\{1\}$. 
Let $O_{1},\ldots,O_{k}$ be conjugacy classes of $G$, $O_{i}\neq  O_{j}$  if 
$i\ne j$. Let 
$\underline{n}=n_1\underline{O}_1+\cdots +n_k\underline{O}_k$, $|\underline{n}|=n$, be as in 
\S~\ref{4.50}. Let $f:X\to Y\times S$ be a smooth, proper family of 
covers of $Y$ branched in $n$ points. Suppose that 
$S$ is connected and there is a point $s_0\in S$ such that 
$f_{s_{0}}:X_{s_{0}}\to Y$ is a $(\Lambda,G)$-cover 
of branching type $\underline{n}$. Then
there exists a unique morphism 
$v:S\to H^{\Lambda,G}_{\underline{n}}(Y)$
such that 
$f:X\to Y\times S$ is equivalent to the pullback
by $v$ of $\phi_{\underline{n}}:\mathcal{X}_{\underline{n}}\to 
Y\times H^{\Lambda,G}_{\underline{n}}(Y)$.
\end{theorem}
\begin{proof}
By \cite[Proposition~3.6]{K8} $f:X\to Y\times S$ is a smooth, proper family 
of $(\Lambda,G)$-covers 
of $Y$. The claim follows from Theorem~\ref{4.28} since the morphism 
$v:S\to H^{\Lambda,G}_{n}(Y)$ of Proposition~\ref{4.8} has image contained in a connected 
component of $H^{\Lambda,G}_{n}(Y)$ which is a connected component of 
$H^{\Lambda,G}_{\underline{n}}(Y)$.
\end{proof}
%%%%%%%%%%
Theorem~\ref{4.28} and Theorem~\ref{4.32a} imply the following ones. We assume in both the setup of \S~\ref{2.0}.
\begin{theorem}\label{4.64}
Let $Z_{S(\Lambda)}(G)=\{1\}$. Let
$\underline{n}=n_1\underline{O}_1+\cdots +n_k\underline{O}_k$, $|\underline{n}|=n$, be as in 
\S~\ref{4.50}. Suppose that $H^{\Lambda,G}_{\underline{n}}(Y) \neq \emptyset$ and that 
$\sigma O_i \sigma^{-1} = O_i$ for every $\sigma \in N_{S(\Lambda)}(G)$ and every
$i=1,\ldots,k$. The algebraic variety $H^{\Lambda,G}_{\underline{n}}(Y)$ is a fine moduli 
variety for the moduli functor $\mathcal{H}^{\Lambda,G}_{Y,\underline{n}}$ of smooth, proper families
of $(\Lambda,G)$-covers of $Y$ of branching type $\underline{n}$. The universal family is 
$\phi_{\underline{n}}:\mathcal{X}_{\underline{n}}\to 
Y\times H_{\underline{n}}^{\Lambda,G}(Y)$. 
\end{theorem}
\begin{theorem}\label{4.65}
Let $G$ be arbitrary nontrivial finite group. 
Let $\underline{n}=n_1\underline{O}_1+\cdots +n_k\underline{O}_k$, $|\underline{n}|=n$, be as in 
\S~\ref{4.50}. Suppose that $H^{\Lambda,G}_{\underline{n}}(Y) \neq \emptyset$ and that 
$\sigma O_i \sigma^{-1} = O_i$ for every $\sigma \in N_{S(\Lambda)}(G)$ and every
$i=1,\ldots,k$. 
The mapping which with every 
$[X\to Y\times S]\in \mathcal{H}^{\Lambda,G}_{Y,\underline{n}}(S)$ associates the 
morphism  $v(S):S\to  H_{\underline{n}}^{\Lambda,G}(Y)$  of  Proposition~\ref{4.8}  is a 
well-defined natural transformation of contravariant functors 
$\phi:\mathcal{H}^{\Lambda,G}_{Y,\underline{n}}\to h_{H_{n}^{\Lambda,G}(Y)}$. 
The couple $(H_{\underline{n}}^{\Lambda,G}(Y),\phi)$ is a coarse moduli variety of 
the moduli functor $\mathcal{H}^{\Lambda,G}_{Y,{\underline{n}}}$. 
\end{theorem}
%%%%%%%%%%%
Let $\Lambda = \{1,\ldots,d\}, G=S_d$ be as in Example~\ref{4.60}. Let $d\geq 3$. 
Then $Z_{S(\Lambda)}(G)=Z(G)=\{1\}$. The next theorem is a particular case of 
Theorem~\ref{4.64}
\begin{theorem}\label{4.66}
Let $Y$ be a  smooth, projective, irreducible curve of genus $g\geq 0$. 
Let $n$ be a positive integer.
Let $d\geq 3$.
Let $O_{1},\ldots,O_{k}$ be conjugacy classes of $S_d$, $O_{i}\neq  O_{j}$  if 
$i\ne j$. Let $\underline{n}=n_1\underline{O}_1+\cdots+n_k \underline{O}_k$, $|\underline{n}| = n$.
Then $H_{\underline{n}}^{\Lambda,S_d}(Y)$, provided it is nonempty, is a fine moduli variety 
for the moduli functor $\mathcal{H}^{\Lambda,S_d}_{Y,\underline{n}}$ of smooth, proper families 
of $d$-sheeted covers of $Y$ with full monodromy group $S_d$ of branching type $\underline{n}$.
One has $H_{\underline{n}}^{\Lambda,S_d}(Y) = H_{\underline{n}}^{S_d}(Y)$ and the universal family is
$\phi_{\underline{n}}:
\Lambda \times^{S_d}\mathcal{C}_{\underline{n}}\to 
Y\times H_{\underline{n}}^{S_d}(Y)$, where 
$\pi_{\underline{n}}: \mathcal{C}_{\underline{n}}\to 
Y\times H_{\underline{n}}^{S_d}(Y)$ is the universal family of $S_d$-covers of $Y$ of branching type
$\underline{n}$ \cite[Theorem~7.8]{K7}.
\end{theorem}
%%%%%%%%%%%%
\begin{remark}\label{4.66a}
Fulton treated in \cite{Fu} the particular case $Y=\mathbb{P}^1$ and $\underline{n}= n\underline{O}$, where 
$O$ is the conjugacy class of transpositions in $S_d$.  He worked over algebraically closed fields of 
arbitrary characteristic and studied families of covers parameterized by schemes.
\end{remark}
%%%%%%%%%%
A cover  $f:X\to Y$ of $Y$ is  a  $(\Lambda,G)$-cover  if 
and only if it is equivalent to \linebreak
$\Lambda \times^{G}C \to Y$ for some 
$G$-cover $p:C\to Y$ of $Y$ (cf. Proposition~\ref{4.39}). 
In the next propositions  we extend this to smooth, 
proper families of covers of $Y$ (cf. also Proposition~\ref{3.45}).
%%%%%%%%%%%
\begin{proposition}\label{4.47}
Suppose $Z_{S(\Lambda)}(G)=\{1\}$.  Let $f:X\to Y\times S$ be a smooth, proper family of 
covers of $Y$ branched in $n$ points. Suppose that 
$S$ is connected and there is a point $s_0\in S$ such that 
$f_{s_{0}}:X_{s_{0}}\to Y$ is a $(\Lambda,G)$-cover of $Y$.
There is an \'{e}tale Galois cover $\mu:T\to S$ with 
Galois group isomorphic to $N_{S(\Lambda)}(G)/G$ 
and a smooth, proper family 
$p:\mathcal{C}_T\to Y\times T$ of 
$G$-covers of $Y$ branched in $n$ points
such that the pullback by $\mu$, $f_{T}:X_{T}\to Y\times T$, 
is equivalent to 
$\Lambda \times^G \mathcal{C}_T\to Y\times T$ 
(cf. Proposition~\ref{3.45}). 
\end{proposition}
\begin{proof}
By \cite[Proposition~3.6]{K8} $f:X\to Y\times S$ is a smooth, proper family of 
 $(\Lambda,G)$-covers of $Y$. Let 
$v:S\to H^{\Lambda,G}_{n}(Y)$ and 
$g:X\to \mathcal{X}$ be the morphisms defined in the proof 
of Theorem~\ref{4.28}, which make Diagram~\eqref{e4.29} Cartesian.
The  morphism $q: H^G_n(Y)\to H^{\Lambda,G}_{n}(Y)$ 
defined by $(D,\underline{m})\mapsto (D,[m])$,
 is an \'{e}tale Galois cover with Galois group isomorphic to 
$N_{S(\Lambda)}(G)/G$ (cf. Proposition~\ref{4.5}(i)). Let $T$ be the fiber product, which fits  in  the  Cartesian 
diagram 
\begin{equation}\label{e3.50a}
\xymatrix{
T\ar[r]^-{\tilde{v}}\ar[d]_-{\mu}&H^G_n(Y)\ar[d]^-{q}\\
S\ar[r]^-{v}&H^{\Lambda,G}_{n}(Y)
}
\end{equation}
The morphism $\mu:T\to S$ is an \'{e}tale Galois cover with Galois group isomorphic to 
$N_{S(\Lambda)}(G)/G$ (cf. \cite[Prop. A.7.1.3]{KM}).
Let $f_{T}:X_{T}\to Y\times T$ be the pullback of 
$f:X\to Y\times S$ by $\mu:T \to S$ (cf. \S~\ref{2.22a}). One has the 
following commutative diagram of morphisms in which the two squares are 
Cartesian
\begin{equation}\label{e3.50}
\xymatrix{
X_T\ar[r]^-{g_{\mu}}\ar[d]_-{f_{T}}&X\ar[d]_-{f}
\ar[r]^-{g}&\mathcal{X}\ar[d]^-{\phi}\\
Y\times T\ar[r]^-{id\times \mu}&Y\times S\ar[r]^-{id\times v}&
Y\times H^{\Lambda,G}_{n}(Y)
}
\end{equation}
Therefore the composed diagram is Cartesian as well 
\cite[Proposition~4.16]{GW}. Let \linebreak
$\psi:\tilde{\mathcal{X}}\to Y\times H^G_n(Y)$ 
be the family of $(\Lambda,G)$-covers of $Y$ defined in 
Proposition~\ref{4.15}. Let $f_{1}:X_{1}\to Y\times T$ 
be its pullback by $\tilde{v}:T\to H^G_n(Y)$. One has the following 
commutative diagram of morphisms in which the left square is  Cartesian  and 
the right one is \eqref{e4.23} 
\begin{equation}\label{e3.51}
\xymatrix{
X_1\ar[r]^-{g_1}\ar[d]_-{f_1}&\tilde{\mathcal{X}}\ar[d]^-{\psi}
\ar[r]^-{\kappa_2}&\mathcal{X}\ar[d]^-{\phi}\\
Y\times T\ar[r]^-{id\times \tilde{v}}&Y\times H^G_n(Y)\ar[r]^-{id\times q}&
Y\times H^{\Lambda,G}_{n}(Y).
}
\end{equation}
The right square is also Cartesian since the canonical morphism of 
$\tilde{\mathcal{X}}$ into the fiber product 
$H^G_n(Y)\times_{H^{\Lambda,G}_{n}(Y)}\mathcal{X}$
is a bijective morphism of  smooth 
algebraic varieties. Therefore the composed diagram is Cartesian.
We have $v\circ \mu = q \circ \tilde{v}$ by \eqref{e3.50a}. Comparing 
\eqref{e3.50} with \eqref{e3.51} we conclude that there is an isomorphism 
$h:X_{1}\to X_T$ such that $f_T\circ h = f_{1}$.
\par
Let $p=\pi_{T}:\mathcal{C}_T\to Y\times T$ be the pullback 
of $\pi:\mathcal{C}\to Y\times H^G_n(Y)$ by \linebreak
$\tilde{v}:T\to H^G_n(Y)$ (cf. \S~\ref{4.14}). One has that 
$\mathcal{C}_T$ is reduced and is isomorphic to the closed subvariety  
$\{(z,t)|p_{2}\circ \pi(z)=\tilde{v}(t)\}$ of $\mathcal{C}\times T$. 
The induced action  
of $G$ is defined by $g(z,t)=(gz,t)$. Let 
$j:\mathcal{C}_T \to \mathcal{C}$ be the $G$-equivariant morphism 
$j(z,t)=z$. Consider the action of $G$ on $\Lambda \times \mathcal{C}$
defined by $g(\lambda,z)=(\lambda g^{-1},gz)$ and the induced action 
on $\Lambda \times \mathcal{C}_T$. Then $id\times j$ is $G$-equivariant.
Let $\rho:\Lambda \times \mathcal{C}\to \tilde{\mathcal{X}}$ be the 
quotient morphism and let 
$\rho_1:\Lambda \times \mathcal{C}_T\to X_1$ be the morphism defined by 
$\rho_1(\lambda,(z,t))=(\rho(\lambda,z),t)$. It is 
$G$-invariant and fits in the 
following commutative diagram of morphisms.
\begin{equation*}
\xymatrix{
\Lambda \times \mathcal{C}_T\ar[r]^-{\rho_{1}}\ar[d]_-{id\times j}&X_1\ar[d]^-{g_1}\ar[r]^-{f_1}&
Y\times T\ar[d]^-{id\times \tilde{v}}\\
\Lambda \times \mathcal{C}\ar[r]^-{\rho}&\tilde{\mathcal{X}}\ar[r]^-{\psi}&
Y\times H^G_n(Y).
}
\end{equation*}
The composed diagram and the right square are both Cartesian, 
therefore the left square is Cartesian \cite[Proposition~4.16]{GW}.
The formation of quotients by $G$ commutes  with 
base change \cite[Prop. A.7.1.3]{KM}, so $\rho_{1}$ induces an
isomorphism $\overline{\rho}_{1}:\Lambda \times \mathcal{C}_T/G \to X_{1}$ over 
$Y\times T$. This proves the proposition since 
$f_{T}:X_{T}\to Y\times T$ is equivalent to $f_{1}:X_{1}\to Y\times T$ as we saw above.
\end{proof}
%%%%%%%%%%%%%%%%%
\begin{proposition}\label{4.48}
Let $f:X\to Y\times S$ be a smooth, proper family of covers of $Y$  branched 
in $n$ points and let $s_{0}\in S$. Suppose that  $f_{s_{0}}:X_{s_{0}}\to  Y$ 
is a $(\Lambda,G)$-cover branched in $n$ points. There exists a Zariski open 
neighborhood $U$ of $s_{0}$,  $U\subset S$, a finite, \'{e}tale,  surjective 
morphism $\mu:T\to U$and a smooth, proper family of $G$-covers of $Y$ branched 
in $n$ points,
$p:\mathcal{C}\to Y\times T$, such that the pullback family 
$f_{T}:X_{T}\to Y\times T$ is equivalent to 
$\Lambda \times^{G}\mathcal{C}\to Y\times T$ (cf. Proposition~\ref{3.45}). 
\end{proposition}
%%%%%%%%%%%%%%%%%
\begin{proof}
Without loss of generality we may suppose that $S$ is connected. 
Then by \linebreak
\cite[Proposition~3.6]{K8} $f:X\to Y\times S$ is a family of 
$(\Lambda,G)$-covers branched in $n$ points. Let $B\subset Y\times S$ be the 
branch locus of $f$ and let $\beta:S\to Y^{(n)}_{\ast}$ be the morphism 
defined by $\beta(s)=B_{s}$ (cf. \cite[Proposition~2.6]{K7}). Let 
$D=\beta(s_{0})$ be the branch locus of $f_{s_{0}}:X_{s_{0}}\to Y$ and let 
$y_0\in Y\setminus D$.  Let  $U=\beta^{-1}((Y\setminus  y_0)^{(n)}_{\ast})$. 
Then $\{y_{0}\}\times U\subset Y\times S\setminus B$. Let 
$V=f^{-1}(\{y_{0}\}\times U)$. The composition 
$V\overset{f}{\lto} \{y_{0}\}\times U\overset{\sim}{\lto} U$ is a finite, \'{e}tale, 
surjective morphism and as we saw in the proof of Theorem~\ref{4.28} the 
pullback family $f_{V}:X_{V}\to Y\times V$ has a morphism 
$\theta:V\to X_{V}$ such that $(f_{V}:X_{V}\to Y\times V,\theta)$ is a 
smooth, proper family of pointed $(\Lambda,G)$-covers of $(Y,y_0)$ 
branched in $n$ points. By  \cite[Proposition~4.18]{K8}  there  exists  an 
\'{e}tale Galois cover $\nu:T\to V$ and a smooth, proper family 
$p:\mathcal{C}\to Y\times T$  of $G$-covers of $Y$ 
branched in $n$ points, such that the pullback of 
$f_{V}:X_{V}\to Y\times V$ by $\nu:T\to V$ is equivalent to 
$\Lambda \times^{G}\mathcal{C}\to Y\times T$. Let $\mu:T\to U$ be 
the composition $T\overset{\nu}{\lto}V\lto U$. Then 
$f_{T}:X_{T}\to Y\times T$ is equivalent to 
$\Lambda \times^{G}\mathcal{C}\to Y\times T$ as claimed.
\end{proof}
%%%%%%%%%
\begin{proposition}\label{4.67}
Suppose that $Z_{S(\Lambda)}(G)=\{1\}$. Let 
$\underline{n}=n_1\underline{O}_1+\cdots +n_k\underline{O}_k$, $|\underline{n}|=n$, be as in 
\S~\ref{4.50}. Let $f:X\to Y\times S$ be a smooth, proper family of 
covers of $Y$ branched in $n$ points. Suppose that 
$S$ is connected and there is a point $s_0\in S$ such that 
$f_{s_{0}}:X_{s_{0}}\to Y$ is a $(\Lambda,G)$-cover 
of branching type $\underline{n}$. Then there exists an \'{e}tale cover
 $\mu:T\to S$ and a smooth, proper family of 
$G$-covers of $Y$ of branching type $\underline{n}$, 
$p:\mathcal{C}_T\to Y\times T$,
such that the pullback by $\mu$,
$f_T:X_T\to Y\times T$ is equivalent to 
$\Lambda \times^{G}\mathcal{C}_T\to Y\times T$
(cf. Proposition~\ref{3.45}). If $\sigma O_i \sigma^{-1} = O_i$ for $\forall \sigma \in N_{S(\Lambda)(G)}$
and every $i=1,\ldots,k$, then $\mu:T\to S$ may be chosen to be an \'{e}tale Galois cover
with Galois group isomorphic to $N_{S(\Lambda)(G)}/G$.
\end{proposition}
\begin{proof}
By Theorem~\ref{4.52} there exists a unique morphism $v:S\to H^{\Lambda,G}_{\underline{n}}(Y)$, such that 
$f:X\to Y\times S$ is equivalent to the pullback of 
$\phi_{\underline{n}}:\mathcal{X}_{\underline{n}}\to 
Y\times H^{\Lambda,G}_{\underline{n}}(Y)$. One uses arguments similar to those of 
Proposition~\ref{4.47} replacing \eqref{e3.50a} by the Cartesian diagram 
\begin{equation}\label{e3.56}
\xymatrix{
T\ar[r]^-{\tilde{v}}\ar[d]_-{\mu}&H^G_{\underline{n}}(Y)\ar[d]^-{q}\\
S\ar[r]^-{v}&H^{\Lambda,G}_{\underline{n}}(Y)
}
\end{equation}
$\pi:\mathcal{C}\to Y\times H^G_n(Y)$ by its restriction 
$\pi_{\underline{n}}:\mathcal{C}_{\underline{n}}\to Y\times H^G_{\underline{n}}(Y)$
and
$\psi:\tilde{\mathcal{X}}\to Y\times H^G_n(Y)$ by 
$\Lambda \times^{G}\mathcal{C}_{\underline{n}}\to Y\times H^G_{\underline{n}}(Y)$.
\end{proof}
%%%%%%%%%%%%%%%%%
\begin{proposition}\label{4.48bis}
Let $f:X\to Y\times S$ be a smooth, proper family of covers of $Y$  branched 
in $n$ points and let $s_{0}\in S$. Suppose that  $f_{s_{0}}:X_{s_{0}}\to  Y$ 
is a $(\Lambda,G)$-cover of branching type 
$\underline{n}=n_1\underline{O}_1+\cdots +n_k\underline{O}_k$.
There exists a Zariski open 
neighborhood $U$ of $s_{0}$,  $U\subset S$, a finite, \'{e}tale,  surjective 
morphism $\mu:T\to U$ and a smooth, proper family of $G$-covers of $Y$ 
of branching type $\underline{n}$,
$p:\mathcal{C}\to Y\times T$, such that the pullback family 
$f_{T}:X_{T}\to Y\times T$ is equivalent to 
$\Lambda \times^{G}\mathcal{C}\to Y\times T$ (cf. Proposition~\ref{3.45}). 
\end{proposition}
%%%%%%%%%%%%%%%%%
\begin{proof}
Without loss of generality we may suppose that $S$ is connected. 
Then by \linebreak
\cite[Proposition~3.6]{K8} $f:X\to Y\times S$ is a family of 
$(\Lambda,G)$-covers branched in $n$ points and every fiber
$f_s:X_s\to Y\times S$ is of branching type $\underline{n}$ since 
the morphism $v:S\to H^{\Lambda,G}_{n}(Y)$ of Proposition~\ref{4.8} 
has image contained in a connected 
component of $H^{\Lambda,G}_{\underline{n}}(Y)$. The same arguments 
as in the proof of Proposition~\ref{4.48}, using 
\cite[Theorem~4.22]{K8} prove the proposition.
\end{proof}
%%%%%%%%%
Our next goal is to study the smooth, proper families of covers of $Y$ at the ramification points.
\begin{block}\label{3.23b}
 Let $D\in Y^{(n)}_{\ast}$, $D=\{b_1,\ldots,b_j,\ldots,b_n\}$. Let us choose
local analytic  coordinates  $s_{i}$ at $b_{i}$, such that $s_{i}(b_{i})=0$, $i=1,\ldots,n$.
Let $y_0\in Y\setminus D$. Let $\epsilon \in \mathbb{R}^+, \epsilon \ll 1$ be such that the 
open   sets   $U_{i}=\{y|s_{i}(y)<\epsilon\}$   have    disjoint    closures 
$\overline{U}_{i}$,     $i=1,\ldots,n$ and 
$\cup_{i=1}^n\overline{U}_i\subset Y\setminus y_{0}$.
Let $N=N_{D}(U_1,\ldots,U_n)\subset (Y\setminus y_0)^{(n)}_{\ast}$ be as in \S~\ref{2.16}.
Let $b=b_j$ and let $U=U_j$. For every $(y,E)\in U\times N$, $E=\{y_1,\ldots,y_n\}$,
let $t_i(y,E) = s_i(y_i)$ and let $t(y,E)=s_j(y)$.
\par
Let $H$ be one of the algebraic varieties $H^G_n(Y,y_0)$, $H^G_n(Y)$, 
$H_n^{\Lambda,G}(Y)$, or \linebreak
$H^{\Lambda,G}_{n,\lambda_0}(Y,y_0)$ 
(cf. \S~\ref{2.16}), \S~\ref{4.1} and \cite[Proposition~6.6]{K7}, 
Proposition~\ref{4.5}, \S~\ref{4.44}). Let 
$\delta:H\to Y^{(n)}_{\ast}$ be the morphism defined respectively by 
$(D,m)\mapsto D$, $(D,\underline{m})\mapsto D$, $(D,[m])\mapsto D$ and 
$(D,m^{N(\lambda_0)})\mapsto D$. It is an \'{e}tale cover of 
$(Y\setminus y_0)^{(n)}_{\ast}$ in the cases $H=H^G_n(Y,y_0)$ or 
$H=H^{\Lambda,G}_{n,\lambda_0}(Y,y_0)$ 
(cf. \cite[Proposition~1.8]{K1} and \cite[Proposition~4.8]{K8}) and 
of $Y^{(n)}_{\ast}$ in the cases $H=H^G_n(Y)$ or 
$H=H_n^{\Lambda,G}(Y)$ (cf. \cite[Proposition~6.6]{K7}
and Proposition~\ref{4.5}). The group $N_{S(\Lambda)}(G)$ acts  by  covering 
automorphisms on $H^G_n(Y,y_0)$ defined by 
$\sigma \ast (D,m) = (D,\sigma m \sigma^{-1})$. Let 
$\nu: H^G_n(Y,y_0)\to U(y_{0})\subset H^G_n(Y)$, 
$\nu_{1}:H^G_n(Y,y_0)\to U_1(y_{0})\subset H_n^{\Lambda,G}(Y)$ and 
$\nu_{2}:H^G_n(Y,y_0)\to H^{\Lambda,G}_{n,\lambda_0}(Y,y_0)$ be the 
morphisms defined respectively by $\nu(D,m)=(D,\underline{m})$, 
$\nu_{1}(D,m)=(D,[m])$, $\nu_{2}(D,m)=(D,m^{N(\lambda_0)})$. These morphisms 
are \'{e}tale Galois covers whose Galois groups are isomorphic 
respectively to $G/Z(G)$, $N_{S(\Lambda)}(G)/Z_{S(\Lambda)}(G)\cdot G$ and 
$N(\lambda_0)$ with actions induced by the $\ast$-action  defined  above. 
The holomorphic map $\delta^{an}$ is a topological  covering  map  onto  its 
image $((Y\setminus y_0)^{(n)}_{\ast}$ or $Y^{(n)}_{\ast})$.  Let  $a\in  H$ 
and let $\delta(a)=D$. Let $N=N_D(U_1,\ldots,U_n)$ be as above. Then 
$\delta^{-1}(N)$ is a disjoint union of open sets biholomorphic to $N$.  Let 
$M$ be the connected component of $\delta^{-1}(N)$ which contains $a$. If 
$H=H^G_n(Y,y_0)$, then $M=N_{(D,m)}(U_1,\ldots,U_n)$ 
(cf. \S~\ref{2.16}). In the other cases if $a$ equals $(D,\underline{m})$, 
$(D,[m])$ or $(D,m^{N(\lambda_0)})$, then $M$ equals the image of 
$N_{(D,m)}(U_1,\ldots,U_n)$ by $\nu$, $\nu_{1}$ or $\nu_{2}$ respectively 
(cf. \S~\ref{4.7}, \cite[\S~4.9]{K8}).
\end{block}
%%%%%%%%%%%%%
In the next two propositions we use the notation of \S~\ref{3.23b}.
\begin{proposition}\label{4.52a}
Let $p:\mathbb{X}\to Y\times H$ be any of the smooth, proper families of 
$(\Lambda,G)$-covers of $Y$ branched in $n$ points 
$\varphi:\mathcal{X}(y_0)\to Y\times H^G_n(Y,y_0)$,
$\psi:\tilde{\mathcal{X}}\to Y\times H^G_n(Y)$, 
$\phi:\mathcal{X}\to Y\times H_n^{\Lambda,G}(Y)$ or 
$\phi_{1}:\mathcal{X}(y_0,\lambda_0)\to 
Y\times H^{\Lambda,G}_{n,\lambda_0}(Y,y_0)$ (cf. \S~\ref{4.44}, 
Proposition~\ref{4.15}, Theorem~\ref{4.22}). Let $B\subset Y\times H$ be 
the branch locus of $p$. Let $x\in \mathbb{X}$ be a point such that 
$p(x)=(b,a)\in B$. Let $\delta(a)=D=
\{b_1,\ldots,b_j,\ldots,b_n\}$, where $b=b_j$.  Let  $N=N_D(U_1,\ldots,U_n)$ 
and let $M$ be the connected component of  $\delta^{-1}(N)$  which  contains 
$a$. Suppose that the cover  $p_{a}:\mathbb{X}_{a}\to  Y$  has  ramification 
index $k$ at $x$. Let $E\subset \mathbb{C}\times U\times N$ be the  
set of zeros of the holomorphic function $z^{k}-(t-t_{j})$ and let 
$p_{1}:E\to U\times N$ be the projection map. There exists a connected, open 
neighborhood $A$ of $x$ in $|\mathbb{X}^{an}|$ such  that  $p(A)=U\times  M$ 
and the following properties hold.
\begin{enumerate}
\item
There exists a biholomorphic map $\theta:A\to E$ such that 
$p_{1}\circ \theta = \linebreak
(id_{U}\times \delta|_{M})\circ p|_{A}$.
\item
The composition $(z,t_{1},\ldots,t_{n})\circ \theta : A\to 
\mathbb{C}^{n+1}$ maps $A$ biholomorphically onto an  open  neighborhood  of 
the origin.
\end{enumerate}
\end{proposition}
%%%%%%%%%%%%%%%
\begin{proof}
The stated local analytic form of $p$ at $x$ was proved for the family \linebreak
$\varphi:\mathcal{X}(y_0)\to Y\times H^G_n(Y,y_0)$ in \cite[Proposition~4.6]{K8} 
and for the family \linebreak
$\phi_{1}:\mathcal{X}(y_0,\lambda_0)\to Y\times H^{\Lambda,G}_{n,\lambda_0}(Y,y_0)$ 
in \cite[Remark~4.14]{K8}. In a  similar  way  one  deduces  the  local 
analytic form of $\psi:\tilde{\mathcal{X}}\to Y\times H^G_n(Y)$ from that of 
$\varphi:\mathcal{X}(y_0)\to Y\times H^G_n(Y,y_0)$ using Diagram~\eqref{e4.17}. 
In fact, the morphism $\varphi$ is $G$-equivariant with respect to the 
$\ast$-actions of $G$. Let $a=\nu(D,m)=(D,\underline{m})$,
$(D,m)\in  H^G_n(Y,y_0)$. Let $N_{(D,m)}(\underline{U}) = N_{(D,m)}(U_1,\ldots,U_n))$. 
Here   $M=\nu(N_{(D,m)}(\underline{U}))$.   The 
condition $Z(G)=\{1\}$ implies that the intersection between 
$N_{(D,m)}(\underline{U})$ and 
$g\ast N_{(D,m)}(\underline{U})=N_{(D,gmg^{-1})}(\underline{U})$ 
is   empty   whenever   $g\neq   1$.   Therefore    $\nu^{an}$    transforms 
biholomorphically $N_{(D,m)}(\underline{U})$ onto $M$ and $\kappa_{1}^{an}$ 
transforms biholomorphically $\varphi^{-1}(U\times N_{(D,m)}(\underline{U})$ onto 
$\psi^{-1}(Y\times M)$.
\par
The local analytic form of $\phi:\mathcal{X}\to Y\times H_n^{\Lambda,G}(Y)$ 
is deduced from that of $\psi:\tilde{\mathcal{X}}\to Y\times H^G_n(Y)$ using 
Diagram~\eqref{e4.23}. In fact, the morphism $\psi$ is 
$N_{S(\Lambda)}(G)/G$-equivariant. 
Let $a=\nu_{1}(D,m)=q(\nu(D,m))$, $(D,m)\in H^G_n(Y,y_0)$. Here 
$M=\nu_{1}(N_{(D,m)}(\underline{U})) = 
q(\nu(N_{(D,m)}(\underline{U})))$. Let 
$\overline{\sigma}=\sigma G\in N_{S(\Lambda)}(G)/G$. The open subsets 
of $|H^G_n(Y)^{an}|$, $\nu(N_{(D,m)}(\underline{U}))$ and 
$\overline{\sigma}\ast \nu(N_{(D,m)}(\underline{U}))$ have a common point 
$(F,\underline{m(F)})=(F,\underline{\sigma m \sigma^{-1}(F)})$, 
$F\in N_{(D,m)}(\underline{U})$ if and only if 
$m(F)\sim_{G}\sigma m \sigma^{-1}(F) \Leftrightarrow 
m\sim_{G}\sigma m \sigma^{-1} \Leftrightarrow 
\overline{\sigma}=\overline{1}$ since  $Z_{S(\Lambda)}(G)=\{1\}$.  Therefore 
$q^{an}$ transforms biholomorphically  $\nu(N_{(D,m)}(\underline{U}))$  onto 
$M$ and $\kappa_{2}^{an}$ transforms biholomorphically \linebreak
$\psi^{-1}(U\times \nu(N_{(D,m)}(\underline{U})))$ onto 
$\phi^{-1}(U\times M)$.
\end{proof}
%%%%%%%%%%%%%%%%
\begin{proposition}\label{4.24f}
Let $f:X\to Y\times S$ be a smooth, proper family of covers of $Y$ 
branched in $n$ points. Let $B\subset Y\times S$ be the branch locus of 
$f$. Let $\beta:S\to Y^{(n)}_{\ast}$ be the morphism defined by 
$\beta(s)=B_{s}$ \cite[Proposition~2.6]{K7}. Let $x\in X$ be  a  point  such 
that $f(x)=(b,s_{0})\in B$. Let 
$B_{s_{0}}=D=\{b_1,\ldots,b_{j},\ldots,b_n\}$, $b=b_{j}$. Let 
$y_{0}\in Y\setminus D$, let $N=N_D(U_1,\ldots,U_n)$ 
be as in \S~\ref{3.23b} and let $U=U_{j}$.
Let $t,\beta_{1},\ldots,\beta_{n}$ be the functions on 
$U\times \beta^{-1}(N)$ defined by $t(y,s)=s_{j}(y)$ and 
$\beta_{i}(y,s)=t_{i}(y,\beta(s))$. Suppose that the cover 
$f_{s_{0}}:X_{s_{0}}\to Y$ has ramification index $k$ at $x$.
There exist an open neighborhood $V\subset |S^{an}|$ of $s_{0}$, 
such that $\beta(V)\subset N$, and an open neighborhood $W\subset  |X^{an}|$ 
of $x$, such that $f(W)=U\times V$, with the following properties.
\par
(i) Let $F\subset \mathbb{C}\times U\times V$ be the set of zeros 
of the holomorphic function \linebreak
$z^{k}-(t-\beta_{j})|_{U\times V}$
and  let  $f_{1}:F\to  U\times  V$  be 
the projection map. There exists a biholomorphic map 
$\vartheta:W\to F$ such that $f_{1}\circ \vartheta = f|_{W}$. 
\par
(ii) The composition $(z,id_{V})\circ \vartheta  :W\to  \mathbb{C}\times  V$ 
maps $W$ biholomorphically onto an open neighborhood of $(0,s_{0})$. 
\end{proposition}
%%%%%%%%%%%%%
\begin{proof}
Replacing $S$ by a connected Zariski open neighborhood  of  $s_{0}$ 
contained in $\beta^{-1}((Y\setminus y_0)^{(n)}_{\ast})$ we  may 
assume that $f_s:X_s\to Y$ is unbranched at $y_{0}$ for every \linebreak
$s\in S$.  Let $\Lambda = f_{s_{0}}^{-1}(y_0)$,
let $m:\pi_1(Y\setminus D,y_0)\to S(\Lambda)$ be the monodromy  homomorphism 
and   let    $G=\Imm(m)$.    Then    $f_{s_{0}}:X_{s_{0}}\to    Y$    is    a 
$(\Lambda,G)$-cover. By \cite[Proposition~3.6]{K8} $f:X\to Y\times S$ is a smooth, proper 
family of $(\Lambda,G)$-covers of $Y$. Without loss of  generality  one  may 
further assume that there is a morphism $\eta:S\to X$, such that 
$(f:X\to Y\times S,\eta)$ is a  family  of  pointed  $(\Lambda,G)$-covers  of 
$(Y,y_0)$. In fact, by an argument of the proof of Theorem~\ref{4.28} this  holds  for  the 
pullback family $f_{T}:X_{T}\to Y\times T$, where $T\to S$ is a certain finite,
\'{e}tale,  surjective  morphism  and  clearly the proof of  the  statements  of  the 
proposition for the family $f_{T}$ implies them for the family $f$. Let 
$u:S\to H^{\Lambda,G}_{n,\lambda_0}(Y,y_0)$ and 
$h:X\to \mathcal{X}(y_0,\lambda_0)$ be the unique morphisms which  make  the 
diagram
\begin{equation}\label{e4.24g}
\xymatrix{
X\ar[r]^-{h}\ar[d]_-{f}&\mathcal{X}(y_0,\lambda_0)\ar[d]^-{\phi_1}\\
Y\times S\ar[r]^-{id\times u}&Y\times H^{\Lambda,G}_{n,\lambda_0}(Y,y_0)
}
\end{equation}
Cartesian according to \cite[Theorem~4.17]{K8}.
Let $u(s_{0})=(D,m^{N(\lambda_0)})=a$, $h(x)=x'$. Denote  
$\mathcal{X}(y_0,\lambda_0)$ by $\mathbb{X}$, 
$H^{\Lambda,G}_{n,\lambda_0}(Y,y_0)$ by $H$, $\phi_1$ by $p$,
$\nu_{2}(N_{(D,m)}(U_1,\ldots,U_n))$ by $M$ and let $A$ be the neighborhood of 
$x'$ as in Proposition~\ref{4.52a}. One has by \linebreak
\cite[Theorem~4.17]{K8} that 
$X\cong S\times_{H}\mathbb{X}$. Therefore 
$X^{an}\cong S^{an}\times_{H^{an}}\mathbb{X}^{an}$ \linebreak
(cf. \cite[\S~1.2]{SGA1}). Let $W=(h^{an})^{-1}(A)$. Then 
$W\cong A\times_{\mathbb{X}^{an}}X^{an}$ 
\cite[Proposition~0.27]{Fi}. Therefore
\begin{equation}\label{e4.24h}
W \cong X^{an}\times_{\mathbb{X}^{an}}A \cong 
(S^{an}\times_{H^{an}}\mathbb{X}^{an})\times_{\mathbb{X}^{an}}A 
\cong S^{an}\times_{H^{an}} A.
\end{equation}
Let $V=u^{-1}(M)$. Then $\beta|_{V}=\delta|_{M}\circ u|_{V}$.
We have $\beta_{i}|_{U\times V}=t_{i}\circ (id_{U}\times \beta|_{V})$. 
Let $E$ be as in Proposition~\ref{4.52a}. This is a smooth, closed complex 
subspace of $\mathbb{C}\times U\times N$, whose ideal sheaf is generated by 
the function $z^{k}-(t-t_{j})$. The inverse image 
$E_{1}=(id_{\mathbb{C}}\times id_{U}\times  \beta^{an}|_{V})^{-1}(E)$  is  a 
closed complex subspace of $\mathbb{C}\times U\times V$ whose ideal sheaf is 
generated by the holomorphic function $z^{k}-(t-\beta_{j})|_{U\times V}$ (cf. \linebreak
\cite[Proposition~0.27]{Fi}). Let $\theta:A\to E$ be the 
biholomorphic map of Proposition~\ref{4.52a}. Let  $A_{1}=A\times_{E}E_{1}$. 
Then the induced map 
$\theta_{1}:A_{1}=A\times_{E}E_{1}\to E\times_{E}E_{1}
\overset{\sim}{\lto} E_{1}$ is a biholomorphic map of complex spaces and one 
has the following commutative diagram of holomorphic maps in which every 
square is Cartesian
\begin{equation}\label{e4.24i}
\xymatrix{
A_1\ar[d]\ar[r]^-{\theta_1}&E_1\ar[d]\ar@{^{(}->}[r]&\mathbb{C}\times U\times V
\ar[d]^-{id\times id\times \beta^{an}|_V}\ar[r]
&U\times V\ar[r]\ar[d]^-{id\times u^{an}|_V}&V\ar@{^{(}->}[r]\ar[d]^-{u^{an}|_V}&S^{an}\ar[d]^-{u^{an}}\\
A\ar[r]^-{\theta}&E\ar@{^{(}->}[r]&\mathbb{C}\times U\times N
\ar[r]&U\times M\ar[r]&M\ar@{^{(}->}[r]&H^{an}
}
\end{equation}
where the bottom midle map is the composition of the projection 
$\mathbb{C}\times U\times N\to U\times N$ and the biholomorphic map 
$(id_U\times \delta^{an}|_M)^{-1}:U\times N\to U\times M$.
Therefore the external rectangle is Cartesian (cf. 
\cite[Proposition~4.16]{GW}). Comparing with \eqref{e4.24h} we conclude that 
$W$ is biholomorphic to $A_{1}$. The complex space $E_{1}$ is reduced since $W$  is  an  open 
subset of $X^{an}$, which is  reduced.  Therefore  $E_{1}=F$.  We  may  thus 
replace $\theta_{1}:A_{1}\to E_{1}$ by a biholomorphic map 
$\vartheta:W\to F$ in Diagram~\eqref{e4.24i} and the map $A_1\to A$ by $h^{an}|_W:W\to A$.
By Proposition~\ref{4.52a}(i) the composition of the bottom maps 
$(id_{U}\times \delta|_{M})^{-1}\circ p_{1}\circ  \theta  :A\to  U\times  M$ 
equals $p|_{A}=\phi_{1}|_{A}$, so by the Cartesian square 
\eqref{e4.24g} the composition of the top maps $W\to U\times V$ in 
Diagram~\eqref{e4.24i} equals $f|_{W}$, therefore 
$f|_{W}=f_{1}\circ \vartheta$. Part~(i) is proved. Part~(ii) follows 
from Proposition~\ref{4.52a}(ii) by pullback, replacing in 
Diagram~\eqref{e4.24i} the map $\mathbb{C}\times U\times N\to U\times M$  by 
the map $(id_{\mathbb{C}}\times \delta^{an}|_{M})^{-1}\circ p_{2}:
\mathbb{C}\times U\times N\to \mathbb{C}\times M$, where 
$p_{2}:\mathbb{C}\times U\times N\to \mathbb{C}\times N$ is the 
projection map and the projection map 
$\mathbb{C}\times U\times V\to U\times V$ by the projection map 
$\mathbb{C}\times U\times V\to \mathbb{C}\times V$. 
\end{proof}
%%%%%%%%%%%%%%%%
\section{Hurwitz moduli varieties parameterizing covers with monodromy group a Coxeter group}\label{s5}

\begin{block}\label{5.1}
We recall some definitions and results from \cite{Hum2}. Let $V$ be a real Euclidean vector space of dimension $\ell$. 
Let $(\alpha,\beta)$ denote the cup product. For every $\alpha \in V$, $\alpha \neq 0$, let $s_{\alpha}$ be the reflection with respect to the hyperplane $H_{\alpha}$, orthogonal to $\alpha$, so 
$s_{\alpha}(\lambda) = \lambda - \frac{2(\alpha,\lambda)}{(\alpha,\alpha)}\alpha$ for $\forall \lambda \in V$.
Let $\Phi \subset V$ be a root system, a finite set of nonzero vectors satisfying the conditions: 
(R1) $\forall \alpha \in \Phi, \Phi \cap \mathbb{R}\alpha = \{\alpha, -\alpha\}$,
(R2) $\forall \alpha \in \Phi, s_{\alpha}(\Phi) = \Phi$. The subgroup $W$ of $GL(V)$ generated by 
$s_{\alpha}, \alpha \in \Phi$, is the associated reflection group. We assume that $W$ is essential, i.e. 
the linear span of $\Phi$ is V. Let $\Delta = \{\alpha_1,\ldots,\alpha_{\ell}\}$ be a simple subsystem of 
$\Phi$, i.e. every vector of $\Phi$ is a linear combination of $\alpha_i, 1\leq i\leq \ell$ with all coefficients either non-negative or non-positive. Let $s_i=s_{\alpha_i}$, $S=\{s_1,\ldots,s_{\ell}\}$. It is known that every finite Coxeter system $(G,S)$ has a representation $\rho: G\to GL(V)$ such that $\rho$ maps $G$ 
onto an essential reflection group and $S$ onto $\{s_{\alpha_1},\ldots,s_{\alpha_{\ell}}\}$ as above 
\cite[Section~6.4]{Hum2}. Let $\Gamma$ be the Coxeter graph of $S$. This is an undirected graph, whose vertex set is $S$ and two vertices $s_i$ and $s_j$ are connected by an edge if the order $m(s_i,s_j)$ of $s_is_j$ is greater then 2, furthermore the edge is labeled by $m(s_i,s_j)$. The Coxeter graph is independent on the choice of $\Delta$ and determines the pair $V, W\subset GL(V)$ up to isometry \cite[Proposition~2.1]{Hum2}. A reflection group is called irreducible if its Coxeter graph is connected. The essential, irreducible reflection groups are classified by their Coxeter graphs and fall into the following types, where the indices indicate $\dim V$ 
\cite[Section~2.4]{Hum2}:
\[
\begin{split}
  &A_{\ell} (\ell \geq 1), B_{\ell} (\ell \geq 2), D_{\ell} (\ell \geq 4), E_6, E_7, E_8, F_4, G_2 = I_2(6),\\
&H_3, H_4, I_2(m) (m\geq 5, m\neq 6).
\end{split}
\]
The reflection groups of the types 
$A_{\ell}, B_{\ell}, D_{\ell}, E_6, E_7, E_8, F_4$ and  $G_2$ are called crystallographic reflection groups, or Weyl groups. They are reflection groups associated with root systems $R$ in the sense of the Lie theory. These are called, after \cite[Section~2.6]{Hum2} crystallographic root systems and satisfy the additional condition 
(R3) $\frac{2(\alpha,\beta)}{(\alpha,\alpha)} \in \mathbb{Z}, \forall \alpha, \beta \in R$
\cite[Chapter~VI]{Bou}, \cite[Chapter~III]{Hum1}. The irreducible crystallographic root systems are classified by their Dynkin diagrams and two different types, $B_{\ell}$ and 
$C_{\ell}$, yield the same reflection group of type $B_{\ell}$.
\end{block}
\begin{example}\label{5.3}
($I_2(m), m\geq 3$, Dihedral group $D_m=<s,r|s^2=1, r^m=1, srs=r^{-1}>$ \cite[Section~1.1]{G-P})
\par
Arrange an $m$-gon in $\mathbb{R}^2$ with center in $(0,0)$, such that one vertex is $(0,1)$.  Let
\[
\Phi = \{e_k = (\cos \frac{k\pi}{m},\sin \frac{k\pi}{m})\; |\; 0\leq k\leq 2m-1\}.
\]
By convention the group $GL(V)$ acts on $\mathbb{R}^2$ on the right. The set $\Phi$ is a root system and the associated reflection group is precisely the group of rotations and reflections which leave the $m$-gon invariant. Here $\alpha_1 = e_0$ and $\alpha_2 = e_{m-1}$ form a simple subsystem $\Delta \subset \Phi$. Let 
$s_1=s_{\alpha_1}, s_2=s_{\alpha_2}$. Then $r=s_1s_2$ is the rotation at angle $\frac{2\pi}{m}$ in clockwise direction, and $W = <s_1,s_2> = <s_1,r> = D_m$. The Coxeter graph has two vertices connected by an edge labeled by $m$.
\end{example}
%%%%%%%%%%%%
Let $W\subset GL(V)$ be an essential, irreducible reflection group in the real Euclidean space $V$. We consider the Hurwitz spaces $H^W_n(Y)$ and $H^W_{\underline{n}}(Y)$ which parameterize Galois covers of $Y$ with Galois group $W$ branched in $n$ points (cf. \cite[Proposition~6.6 and \S~7.7]{K7}). Our goal is to determine when they are fine moduli varieties. By \cite[Theorem~7.4 and Theorem~7.8]{K7} we need to determine $Z(W)$, the center of $W$. We include some material on reflection groups which should be well-known, but we were unable to find proper references.
\par
Given a root system $\Phi$ denote by $\Phi'$  the set of unit vectors proportional to the vectors of $\Phi$. Then 
$\Phi'$ is a root system and it determines the same reflection group $W$ as $\Phi$.
\begin{definition}\label{5.4}
Let $\Phi\subset V$ be a root system, which spans $V$. Let 
\[
A'(\Phi) = \{\sigma \in GL(V) | \sigma(\Phi') = \Phi'\}.
\]
\end{definition}
Recall that if $R\subset V$ is a crystallographic root system, then 
$A(R) = \{\sigma \in GL(V) | \sigma(R) = R\}$ \cite[Ch. VI \S~1]{Bou}. If $R$ is a root system of vectors of equal length, then $A(R) = A'(R)$. 
\begin{proposition}\label{5.4a}
Let $\Phi \subset V$ be a root system which spans $V$. Let $W$ be the associated reflection group. Then 
$A'(\Phi)$ coincides with the normalizer of $W$ in the orthogonal group $O(V)$
\end{proposition}
\begin{proof}
We may assume, without loss of generality, that $\Phi$ consists of unit vectors. Let $\sigma \in A'(\Phi)$. The argument of \cite[Lemma~9.2]{Hum1} shows that $\sigma s_{\alpha} \sigma^{-1} = s_{\sigma(\alpha)}$ for 
$\forall \alpha \in \Phi$ and $(\sigma(\alpha),\sigma(\beta)) = (\alpha,\beta)$ for 
$\forall \alpha,\beta \in \Phi$. This implies that $\sigma W \sigma^{-1} = W$, since 
$W=<s_{\alpha}|\alpha \in \Phi>$. Let $\Delta = \{\alpha_1,\ldots,\alpha_{\ell}\}\subset \Phi$ be a simple system. Then $(\sigma(\alpha_i),\sigma(\alpha_j)) = (\alpha_i,\alpha_j)$ for $\forall i,j$, hence $\sigma \in O(V)$, since $\{\alpha_1,\ldots,\alpha_{\ell}\}$ is a basis of $V$. This shows that $\sigma \in N_{O(V)}(W)$.
\par
Viceversa, let $\sigma \in O(V)$ and let $\sigma W \sigma^{-1} = W$. One has 
$\sigma s_{\alpha} \sigma^{-1} = s_{\sigma(\alpha)}$ for $\forall \alpha \in \Phi$, since 
$\sigma \in O(V)$. Hence every reflection $s_{\sigma(\alpha)}$ belongs to $W$. 
By \cite[Proposition~1.14]{Hum2} $s_{\sigma(\alpha)} = s_{\beta}$ for some $\beta \in \Phi$. Hence 
 $\sigma(\alpha) = \beta$ or $\sigma(\alpha) = -\beta$. We conclude that $\sigma \in A'(\Phi)$.
\end{proof}
In the next proposition we give a description of $A'(\Phi)$ similar to the one of $A(R)$ in the crystallographic case (cf. \cite[Ch. VI \S~4 n.2]{Bou} and \cite[Section~12.2]{Hum1}).
\begin{proposition}\label{5.6}
Let $\Phi \subset V$ be a root system which spans $V$. Let $\Phi'$ be the root system of unit vectors proportional to those of $\Phi$. Let $\Delta$ be a simple system of $\Phi'$ and let $\Gamma$ be the associated Coxeter graph. Let $E = \{\sigma \in A'(\Phi) | \sigma(\Delta) = \Delta\}$. Then $A'(\Phi)$ is a semidirect product of $W$ and $E$. Furthermore $E$ is isomorphic to the group of automorphisms of $\Gamma$, i.e. the group of permutations of the set of vertices of $\Gamma$ which preserves the labeling of edges.
\end{proposition}
\begin{proof}
We may assume, without loss of generality, that $\Phi$ consists of unit vectors. For every $\sigma \in A'(\Phi)$ the subset $\sigma(\Delta)$ of $\Phi$ is a simple system. The simple transitivity of $W$ on the set of simple systems of $\Phi$ \cite[Section~1.2 and Section~1.8]{Hum2} implies that $A'(\Phi) = W\cdot E$ ad 
$W\cap E = \{id_V\}$. Let $\alpha, \beta \in \Delta$ and let $m(\alpha,\beta)$ be the order of 
$s_{\alpha}s_{\beta}$. Then $(\alpha,\beta) = -\cos(\frac{\pi}{m(\alpha,\beta)})$. Therefore every 
$\sigma \in E$ induces an automorphism of $\Gamma$, since $\sigma \in O(V)$. Viceversa, every automorphism of 
$\Gamma$ induces an isometry $\sigma:V\to V$, such that $\sigma(\Delta)=\Delta$. For every $\alpha \in \Delta$ 
one has $s_{\sigma(\alpha)}=\sigma s_{\alpha} \sigma^{-1}$. This imples that $\sigma W \sigma^{-1} = W$, since 
$W = <s_{\alpha} | \alpha \in \Delta>$. Therefore $\sigma \in E$ by Proposition~\ref{5.4a}.
\end{proof}
%%%%%%%%%%%%
\begin{lemma}[\cite{Hum2} 6.3 Exercise~1]\label{5.7}
Let $W\subset GL(V)$ be an essential, irreducible reflection group. Let $Z(W)$ be its center. Let 
$\Delta = \{\alpha_1,\ldots,\alpha_{\ell}\}$ and let $S=\{s_{\alpha_1},\ldots,s_{\alpha_{\ell}}\}$ be as in 
\S~\ref{5.1}. Let $w_0\in W$ be the element of maximal length with respect to $S$. If\; $-id_V\in W$, 
then $w_0=-id_V$ and $Z(W) = \{1,w_0\} = \{id_V,-id_V\}$. If\; $-id_V\notin W$, then $Z(W) = \{1\} = \{id_V\}$.
\end{lemma}
\begin{proof}
The arguments of \cite[Section~10.4]{Hum1} show that $W$ acts irreducibly on $V$. By 
\cite[Ch. V \S~2]{Bou} every linear endomorphism of $V$, which commutes with $W$ equals $c\cdot id_V$ for some 
$c\in \mathbb{R}$. Apply this to any $\sigma \in Z(W)$. If $\sigma \neq id_V$, then $\sigma = -id_V$, since 
$\sigma$ is orthogonal. This shows that if $-id_V \notin W$, then $W$ has trivial center. If $-id_V \in W$, then 
$Z(W) = \{id_V,-id_V\}$. The element $-id_V\in W$
transforms the chamber 
$C = \{x\in V | (\alpha_i,x) > 0, 1\leq i\leq \ell\}$ into $-C$, therefore $-id_V = w_0$, since $w_0$ is the unique element of $W$ with this property.
\end{proof}
%%%%%%%%%%%%
\begin{example}\label{5.8}
Let $D_m=<s,r|s^2=1, r^m=1, srs=r^{-1}>$, $m\geq 3$, be the dihedral group of order $2m$, a reflection group 
$W\subset \mathbb{R}^2$ of type 
$I_2(m)$. If $m$ is odd, then $Z(D_m)=\{1\}$. If $m=2k$, then $Z(D_m)=\{1,r^k\}$. For every 
$m\geq 3$ one has $A'(\Phi)/W \cong \mathbb{Z}_2$. An element of $A'(\Phi)\setminus W$ is the rotation at angle 
$\frac{\pi}{m}$ in clockwise direction.
\end{example}
%%%%%%%%%%%%
\begin{proposition}\label{5.8a}
Let $W\subset GL(V)$ be an essential, irreducible reflection group. Then $Z(W) = \{id_V,-id_V\}$ if $W$ is 
of one of the following types: $A_1, B_{\ell}, D_{\ell}$ if $\ell$ is even, $E_7, E_8, F_4, G_2, H_3, H_4$ and 
$I_2(m)$ if $m$ is even. The center of $W$ is trivial if $W$ is of one of the following types: $A_{\ell}$ 
if $\ell \geq 2$, $D_{\ell}$ if $\ell$ is odd, $E_6$ and $I_2(m)$ if $m$ is odd.
\end{proposition}
\begin{proof}
We use Lemma~\ref{5.7}. If $W$ is a Weyl group associated with a crystallographic root system $R$, then 
$-id_V\in A(R)$ and it induces an automorphism of the Dynkin diagram (cf. \cite[Ch. VI \S~4 n.2]{Bou}, or 
\cite[Section~12.4]{Hum1}). These diagrams have no nontrivial automorphisms for the types 
$B_{\ell}, E_7, E_8, F_4$ and $G_2$, so $-id_V\in W$ in these cases. Similarly in the cases $H_3$ and $H_4$ one has $-id_V\in A'(\Phi)$ and the Coxeter graph has no nontrivial automorphisms, therefore $-id_V\in W$ by 
Proposition~\ref{5.6}. The case $I_2(m)$ was treated ih Example~\ref{5.8}. The remaining cases $A_{\ell}, 
D_{\ell}$ and $E_6$ are treated in \cite[Ch. VI \S~4]{Bou}, where it is proved that $-id_V \in W$ if $R$ is of type $D_{\ell}$ with even $\ell \geq 4$ and $-id_V\notin W$ if $R$ is of type $A_{\ell}$ with $\ell \geq 2$, 
$D_{\ell}$ with odd $\ell \geq 5$ and $E_6$.
\end{proof}
%%%%%%%%%%%%%%
By theorems 7.4, 7.8, 7.6 and 7.9 of \cite{K7} we obtain the following result.
\begin{theorem}\label{5.7a}
Let $Y$ be a smooth, projective, irreducible curve. Let $n$ be a positive integer. Let $(W,S)$ be a finite, irreducible Coxeter group. Let $O_{1},\ldots,O_{k}$ be conjugacy classes of $G$, $O_{i}\neq  O_{j}$  if 
$i\ne j$. Let $\underline{n}=n_1\underline{O}_1+\cdots +n_k\underline{O}_k$, 
$|\underline{n}|=n$, be as in \S~\ref{4.50}. Then the Hurwitz spaces $H^W_n(Y)$ and $H^W_{\underline{n}}(Y)$, 
provided nonempty, are fine moduli varieties, for the corresponding moduli functors of smooth, proper families of $W$-covers of $Y$, if $W$ is of type $A_{\ell}$ with $\ell \geq 2$, $D_{\ell}$ with odd $\ell \geq 5$, $E_6$ and 
$I_2(m)$ with odd $m \geq 5$. In the remaining cases $H^W_n(Y)$ and $H^W_{\underline{n}}(Y)$ are coarse moduli varieties.
\end{theorem}
%%%%%%%%%%%%%%
\begin{block}\label{5.10}
Let $\Phi \subset V$ be a root system which spans $V$ and let $W$ be the associated reflection group. Let $\Delta = \{\alpha_1,\ldots,\alpha_{\ell}\}\subset \Phi$ be a simple system. Let $\omega_1,\ldots,\omega_{\ell}$ be nonzero vectors which satisfy $(\omega_i,\alpha_j)=0$ if $i\neq j$, $(\omega_i,\alpha_i)>0$, $i,j=1,\ldots,\ell$. In the crystallographic case, $\Phi = R$, we let $\omega_i$ be the fundamental weights of the root system $R$. These are vectors in $V$ which satisfy 
$(\omega_i,\alpha_j^{\vee})=\delta_{ij}$, where $\alpha_j^{\vee} = \frac{2\alpha_j}{(\alpha_j,\alpha_j)}$, 
$i,j=1,\ldots,\ell$. Every $\omega_i$ belongs to the closure $\overline{C}$, where $C$ is the chamber 
$C = \{x\in V | (x,\alpha_i) > 0, 1\leq i\leq \ell\}$. The isotropy subgroup of $\omega_i$ in $W$ is the maximal parabolic  
subgroup $W_i=<s_1,\ldots,s_{i-1},s_{i+1},\ldots,s_{\ell}>$, where $s_j=s_{\alpha_j}$, $j=1,\ldots,\ell$,
\cite[Theorem~1.12]{Hum2}. Let $\lambda \in \{\omega_1,\ldots,\omega_{\ell}\}$ and let 
$\Lambda = W\lambda =\{\lambda_1,\ldots,\lambda_d\}$. Define a right action of $W$ on $\Lambda$ by 
$\lambda_k w = w^{-1}(\lambda_k)$. If $\lambda = \omega_i$ there is a $W$-equivariant bijection between $\Lambda$ and the set of right cosets $\{W_iw |w\in W\}$.
\end{block}
%%%%%%%%%%%%%
\begin{example}\label{5.11}
Consider the dihedral group $D_m$ as in Example~\ref{5.3}. Here $\Delta = \{\alpha_1,\alpha_2\} = 
\{e_0,e_{m-1}\}$. Let $\omega_1 = \vec{OP}$, where $P$ is the vertex $(0,1)$ of the $m$-gon and let $\omega_2$ be its rotation at angle $\frac{\pi}{m}$ in clockwise direction. The orbit $W\omega_1$ consists of the $m$ unit vectors with initial point the origin and terminal point one of the vertices of the $m$-gon. The orbit 
$W\omega_2$ consists of the $m$ unit vectors which are positive multiples of the vectors with initial point the origin and terminal point one of the medians of the sides of the $m$-gon. Notice that $\Phi = W\omega_1\cup W\omega_2$.
\end{example}
%%%%%%%%%%%%%
Let $W$ and $\Lambda$ be as in \S~\ref{5.10}. We consider the Hurwitz spaces $H_n^{\Lambda,W}(Y)$ and wish to determine when they are fine moduli varieties for the moduli functor of smooth, proper families of $(\Lambda,W)$-covers of $Y$ branched in $n$ points. By Theorem~\ref{4.28} we need to determine the centralizer $Z_{S(\Lambda)}(W)$.
\par
Let $G$ be a finite group which acts transitively and faithfully on the right on a set $\Lambda$. Identify $G$ with its image in the symmetric group $S(\Lambda)$. Let
\[
\Aut_G(\Lambda) = \{\varphi : \Lambda \to \Lambda | \varphi \; \text{is bijective},\; 
\varphi(\lambda g)=\varphi(\lambda)g, \forall \lambda \in \Lambda, \forall g\in G \}.
\]
Then $\Aut_G(\Lambda)\cong Z_{S(\Lambda)}(G)$. In fact the map which associates with every 
$\varphi \in \Aut_G(\Lambda)$ the permutation $\sigma \in S(\Lambda)$, such that 
$\varphi(\lambda) = \lambda \sigma^{-1}$ is the required isomorphism. The following statement is proved 
in \cite[Appendix~B \S~2]{Mas}.
\begin{lemma}\label{5.12}
Let $G$ be a finite group which acts transitively and faithfully on the right on a set $\Lambda$. Let
$\lambda_0\in \Lambda$ and let $H$ be the isotropy group of $\lambda_0$. Let 
$\Sigma = \{\lambda \in \Lambda | \lambda h = \lambda \; \text{for}\; \forall h\in H\}$. Then $\Aut_G(\Lambda)$ acts transitively
and freely on $\Sigma$. In particular $|\Sigma| = |\Aut_G(\Lambda)| = |Z_{S(\Lambda)}(G)|$.
\end{lemma}
%%%%%%%%%%%
\begin{lemma}\label{5.12a}
Let $\Phi, W, \Delta \subset \Phi, \lambda \in \{\omega_1,\ldots,\omega_{\ell}\}, \Lambda = W\lambda$ be as in 
\S~\ref{5.10}. Suppose that $W$ is irreducible. If $-\lambda \notin \Lambda$, then $Z_{S(\Lambda)}(W) = \{id\}$. 
If $-\lambda \in \Lambda$, then $Z_{S(\Lambda)}(W) = \{id, \sigma\}$, where $\sigma \in S(\Lambda)$ is the permutation induced by $-id_V$.
\end{lemma}
\begin{proof}
Let $\lambda = \omega_i$. The span of $W\lambda$ is a $W$-invariant subspace of $V$, hence it coincides with 
$V$, since $W$ acts irreducibly on $V$. Therefore $W$ acts faithfully on $\Lambda$. By 
\cite[Theorem~1.12]{Hum2} the isotropy group $H$ of $\lambda$ is the parabolic subgroup 
$<s_1,\ldots,\overset{\wedge}{s_{i}},\ldots,s_{\ell}>$. Let $V'$ be the span of 
$\{\alpha_1,\ldots,\overset{\wedge}{\alpha_{i}},\ldots,\alpha_{\ell}\}$. By \cite[Proposition~1.10]{Hum2} 
$\Phi'=\Phi \cap V'$ is a root system , its subset  
$\{\alpha_1,\ldots,\overset{\wedge}{\alpha_{i}},\ldots,\alpha_{\ell}\}$ is 
a simple system and the corresponding reflection group is $W' = 
<s_1,\ldots,\overset{\wedge}{s_{i}},\ldots,s_{\ell}> = H$. One has an orthogonal decomposition of 
$W'$-invariant subspaces $V = V' \oplus \mathbb{R}\lambda$ and $(V')^{W'}=0$. Therefore 
$V^{H} = \mathbb{R}\lambda$. This shows that every element of $\Lambda$ fixed by $H$ is of the form 
$c\lambda$ for some $c\in \mathbb{R}$. Since $||w(\lambda)|| = ||\lambda||$ for $\forall w\in W$ this is possible 
only if $c=\pm 1$. We obtain by Lemma~\ref{5.12} that if $-\lambda \notin \Lambda$, then 
$Z_{S(\Lambda)}(W) = \{id\}$ and if $-\lambda \in \Lambda$, then $|Z_{S(\Lambda)}(W)|=2$. In the latter case 
$-w\lambda = w(-\lambda)$ for $\forall w\in W$, so $-id_V$ induces a permutation 
$\sigma \in S(\Lambda)$ which belongs to $Z_{S(\Lambda)}(W)$. Therefore $Z_{S(\Lambda)}(W) = \{id, \sigma\}$.
\end{proof} 
%%%%%%%%%%
\begin{block}\label{5.14}
The Dynkin diagrams of the root systems ot type $A_{\ell}, D_{\ell}$ and $E_6$ have the following form according to \cite[Ch. VI]{Bou}:
\begin{equation*}
\xymatrix{
A_{\ell}:\ar@{}[r] & \alpha_1 \ar@{-}[r] & \alpha_2 \ar@{-}[r] & \dots \ar@{-}[r] & 
\alpha_{\ell -1} \ar@{-}[r] &\alpha_{\ell}\\
&&&&& \alpha_{\ell -1}\ar@{-}[ld]\\
D_{\ell}:\ar@{}[r] & \alpha_1 \ar@{-}[r] & \alpha_2 \ar@{-}[r] & \dots \ar@{-}[r] & \alpha_{\ell -2} \ar@{-}[rd]\\
&&&&& \alpha_{\ell}\\
E_6:\ar@{}[r] & \alpha_1 \ar@{-}[r] & \alpha_3 \ar@{-}[r] & \alpha_4 \ar@{-}[r]\ar@{-}[d] & 
\alpha_5 \ar@{-}[r] &\alpha_6\\
&&&\alpha_2
}
\end{equation*}
\end{block}
%%%%%%%%%%%
\begin{proposition}\label{5.14a}
Let $W\subset GL(V)$ be an essential, irreducible reflection group. Let $\Phi$, 
$\Delta = \{\alpha_1,\ldots,\alpha_{\ell}\} \subset \Phi$, $\omega_1,\ldots,\omega_{\ell}$, 
$\lambda = \omega_i$, $\Lambda = W\lambda$ be as in \S~\ref{5.10}. 
Then $Z_{S(\Lambda)}(W)=\{id\}$ in the following cases:
\begin{enumerate}
\item
$W$ is of type $A_{\ell}$, $\ell \geq 2$, $\omega_i$ is an arbitrary fundamental weight of $R$ unless 
$\ell$ is odd and $i=\frac{\ell +1}{2}$;
\item
$W$ is of type $D_{\ell}$, $\ell$ is odd integer $\geq 5$, $\omega_i$ is one of the semispinor weights 
$\omega_{\ell -1}$ or $\omega_{\ell}$;
\item
$W$ is of type $E_6$, $\omega_i$ is one of the fundamental weights $\omega_1, \omega_3, \omega_5, \omega_6$;
\item
$W$ is of type $I_2(m)$, $m$ is odd, $\omega_i$ is any of $\omega_1$ or $\omega_2$.
\end{enumerate}
In all other cases $Z_{S(\Lambda)}(W) = \{id,\sigma\}$, where $\sigma \in S(\Lambda)$ is the permutation of 
$W\lambda$ induced by $-id_V$.
\end{proposition}
\begin{proof}
We apply Lemma~\ref{5.12a}. If $Z(W) \neq id_V$, then $Z(W) =\{id_V,-id_V\}$ according to Lemma~\ref{5.7}. Therefore $|Z_{S(\Lambda)}(W)| = 2$ for every $\omega_i$, $i=1,\ldots,\ell$. By Proposition~\ref{5.8a} it remains to consider the types $A_{\ell}, \ell \geq 2$, $D_{\ell}$, if $\ell$ is odd, $E_6$ and $I_2(m)$ if $m$ is odd. In the latter case $-id_V$ transforms $W\omega_1$ in $W\omega_2$ (cf. Example~\ref{5.11}), hence 
$-\lambda \notin \Lambda$ for every $\lambda \in \{\omega_1,\omega_2\}$. Suppose that $\Phi = R$ is a crystallographic root system. Let $<\alpha,\beta>=\frac{2(\alpha,\beta)}{(\beta,\beta)}$ for $\forall \alpha, \beta \in R$. Recall that $A(R) = \{\sigma \in GL(V)|\sigma(R)=R\}$. Every $\sigma \in A(R)$ satisfies 
$<\sigma(\alpha),\sigma(\beta)> = <\alpha,\beta>$, $\forall \alpha,\beta \in R$. Since $<\alpha,\beta>$ is linear 
with respect to the first argument and $R$ spanns $V$ one has $<\sigma(x),\sigma(\beta> = <x,\beta>$ for $\forall x\in V$ and $\forall \beta \in R$. This shows that the bijection $\omega_i \leftrightarrow \alpha_i$ between the set of fundamental weghts and $\Delta$ is equivariant with respect to the action of 
$E = \{\sigma \in A(R)| \sigma(\Delta) = \Delta\}$. The group $E$ is isomorphic to the group of automorphisms of the Dynkin diagram associated with $\Delta$ and $A(R) = E\cdot W$ is a semidirect product of $E$ and $W$ 
\cite[Section~12.2]{Hum1}. This shows that $A(R)$ acts on the set of $W$-orbits of the fundamental weights 
$\{\omega_1,\ldots,\omega_{\ell}\}$ compatibly with the action of $E$ on 
$\Delta = \{\alpha_1,\ldots,\alpha_{\ell}\}$. In each of the three cases, $A_{\ell}, \ell \geq 2$, 
$D_{\ell}$, $\ell$ is odd $\geq 5$ and $E_6$, the group of automorphisms of the Dynkin diagram is 
cyclic of order 2, generated by $\tau$ where: in the case $A_{\ell}$, $\tau(\alpha_i)=\alpha_{\ell+1-i}$; in the case $D_{\ell}$, $\tau(\alpha_i)=\alpha_i$ if $1\leq i\leq \ell-2$, and $\tau(\alpha_{\ell-1}) = \alpha_{\ell}$ and in the case $E_6$, $\tau(\alpha_1)=\alpha_6$, $\tau(\alpha_3)=\alpha_5$, $\tau(\alpha_2)=\alpha_2$ and 
$\tau(\alpha_4)=\alpha_4$ (cf. \S~\ref{5.14}). In all these cases $-id_V \in A(R)\setminus W$ 
\cite[Ch. VI \S~4]{Bou}, hence $-id_V$ acts as an involution on the set of the orbits 
$W\omega_1,\ldots,W\omega_{\ell}$ compatibly with the action of $\tau$ on $\Delta$. Therefore in the case 
$A_{\ell}, \ell \geq 2$ one has $-\omega_i \in W\omega_{\ell +1-i}$, $1\leq i \leq \ell$, in the case 
$D_{\ell}$ with odd $\ell \geq 5$ one has $-\omega_i \in W\omega_i$, if $1\leq i\leq \ell -2$,  
$-\omega_{\ell -1} \in W\omega_{\ell}$ and in the case $E_6$ one has $-\omega_1 \in W\omega_6$, 
$-\omega_3 \in W\omega_5$, $-\omega_2 \in W\omega_2$, $-\omega_4 \in W\omega_4$. This shows that 
$-\lambda \notin \Lambda$ and $Z_{S(\Lambda)}(W) = \{id\}$ precisely in the cases listed in the proposition.
\end{proof}
%%%%%%%%%%
\begin{remark}\label{5.18}
Let $W\subset GL(V)$ be a reflection group associated with a root system $\Phi \subset V$ which spans $V$. Let 
$\Phi'$ be the root system of unit vectors proportional to those of $\Phi$. Let 
$\Delta = \{\alpha_1,\ldots,\alpha_{\ell}\} \subset \Phi'$ be a simple system, let 
$S=\{s_{\alpha_1},\ldots,s_{\alpha_{\ell}}\}$ and let $\Gamma$ be the Coxeter graph of $S$. Let 
$\omega_1,\ldots,\omega_{\ell}$ be unit vectors in $V$ such that $(\omega_i,\alpha_j) = 0$ for 
$\forall i\neq j$ and $(\omega_i,\alpha_i) > 0$, $i,j=1,\ldots, \ell$. The same arguments as in 
Proposition~\ref{5.14a} using Proposition~\ref{5.6} show that the group 
$A'(\Phi) = \{\sigma \in GL(V)|\sigma(\Phi')=\Phi'\}$ acts on the set of $W$-orbits 
$\{W\omega_1,\ldots,W\omega_{\ell}\}$ compatibly with the action of the group of automorphisms of the Coxeter graph on $\Delta = \{\alpha_1,\ldots,\alpha_{\ell}\}$.
\end{remark}
%%%%%%%%%%%%%%
By Theorem~\ref{4.28}, Theorem~\ref{4.32a} and Theorem~\ref{4.52} we obtain the following result about the smooth, proper families of 
$(\Lambda,W)$-covers of $Y$ branched in $n$ points.
\begin{theorem}\label{5.19}
Let $Y$ be a smooth, projective, irreducible curve of genus $g\geq 0$. Let $n$ be a positive integer. Let 
$W\subset GL(V)$ be an essential, irreducible reflection group in the real Euclidean space $V$. 
Suppose that $W$ can be generated by $2g+n-1$ elements. If $W$ is a Weyl group associated with a root system $R$ with basis $\Delta = \{\alpha_1,\ldots,\alpha_{\ell}\}$, let $\lambda \in V$ be one of the fundamental weights 
$\omega_i$, where $\frac{2(\omega_i,\alpha_j)}{(\alpha_j,\alpha_j)} = \delta_{ij}$, $i,j=1,\ldots,\ell$. If 
$W$ is a reflection group of type $H_3$, $H_4$ or $I_2(m), m\geq 5, m\neq 6$, let $\lambda$ be one of the vectors 
$\omega_i, i=1,\ldots,\ell$ as in \S~\ref{5.10}. Let $\Lambda = W\lambda = \{\lambda_1,\ldots,\lambda_d\}$. 
Define a right action of $W$ on $\Lambda$ by $\lambda_kw=w^{-1}(\lambda_k), k=1,\ldots,d$. Then 
$H_n^{\Lambda,W}(Y)$ is a fine moduli variety for the moduli functor 
$\mathcal{H}^{\Lambda,W}_{Y,n}$ of smooth, proper families of 
$(\Lambda,W)$-covers of $Y$ branched in $n$ points (cf. \S~\ref{2.22a}) in the following cases (we use the enumeration of the fundamental weights as in \cite[Ch. VI \S~4]{Bou}):
\begin{enumerate}
\item
$W$ is of type $A_{\ell}$, $\ell \geq 2$, $\lambda$ is an arbitrary fundamental weight of $R$,
different from $\omega_{\frac{\ell +1}{2}}$ if $\ell$ is odd;
\item
$W$ is of type $D_{\ell}$, $\ell$ is odd integer $\geq 5$, $\lambda$ is one of the semispinor weights 
$\omega_{\ell -1}$ or $\omega_{\ell}$;
\item
$W$ is of type $E_6$, $\lambda$ is one of the fundamental weights $\omega_1, \omega_3, \omega_5, \omega_6$;
\item
$W$ is of type $I_2(m)$, $m$ is odd, $\lambda$ is any of the vectors $\omega_1,\omega_2$.
\end{enumerate}
In the remaining cases $H_n^{\Lambda,W}(Y)$ is a coarse moduli variety for the moduli functor 
$\mathcal{H}^{\Lambda,W}_{Y,n}$. 
Let $O_{1},\ldots,O_{k}$ be conjugacy classes of $W$, $O_{i}\neq  O_{j}$  if 
$i\ne j$. Let $\underline{n}=n_1\underline{O}_1+\cdots +n_k\underline{O}_k$, 
$|\underline{n}|=n$, be as in \S~\ref{4.50}. Suppose that $H_{\underline{n}}^{\Lambda,W}(Y) \neq \emptyset$.
Then, in the cases listed above, the family $\phi_{\underline{n}}:\mathcal{X}_{\underline{n}}\to 
Y\times H^{\Lambda,W}_{\underline{n}}(Y)$ is universal for smooth, proper families of $(\Lambda,W)$-covers of $Y$ of branching type $\underline{n}$.
\end{theorem}
\begin{example}\label{5.20}
The case $A_{\ell}, \ell \geq 2$ and $\lambda = \omega_1$ was treated in Theorem~\ref{4.66}. 
Let $F\subset \mathbb{P}^3_{\mathbb{C}}$ be a nonsingular cubic surface. It is known that the set
\[
R = \{\alpha \in \Pic F | (K_F,\alpha)_F = 0, (\alpha,\alpha)_F = -2\}
\]
is a root system of type $E_6$ in the vector space 
$V=\{x\in \mathbb{R}\otimes_{\mathbb{Z}}\Pic F | (K_F,x)_F = 0 \}$, endowed with the negative definite symmetrc bilinear form $(\; |\; )$, restriction of $(\; |\; )_F$ on $V$ \cite[Ch.IV \S~3]{Man}, \cite{Dem}. Let 
$\Lambda = \{\ell_1,\ldots,\ell_{27}\}$ be the set of 27 lines in $F$. Their classes in $\Pic F$ are determined by the equalities $(\ell,\ell)_F = -1$, $(K_F,\ell)_F = -1$. Let $W$ be the Weyl group of $R$. Then $W$ acts on 
$\Lambda$ and it is known that there is a $W$-equivariant bijection between $\Lambda$ and the orbit $W\omega_6$
\cite[\S~8.7]{K5}. We obtain from Theorem~\ref{5.19} that its claims hold for $(\Lambda,W)$-covers of $Y$, 
where $W$ is a Weyl group of type $E_6$ acting on the set of 27 lines in a nonsingular cubic surface . 
$F\subset \mathbb{P}^3_{\mathbb{C}}$. Hurwitz spaces ot this type were object of study in \cite{Al}.
\end{example}

\end{document}